\documentclass[a4paper,12pt,reqno]{amsart}
\usepackage{amsfonts}
\usepackage{amsmath}
\usepackage{amssymb}
\usepackage[a4paper]{geometry}
\usepackage{mathrsfs}
\usepackage{csquotes}
\usepackage{enumitem}
\usepackage{dirtytalk}
\usepackage{comment}
\usepackage{nccmath}
\usepackage{pgfplots}
\pgfplotsset{compat=1.17}
\usepackage{needspace}
\usepackage{breakcites}

\usepackage[colorlinks]{hyperref}
\usepackage[symbol]{footmisc}

\numberwithin{equation}{section}
\theoremstyle{plain}
\newtheorem{thm}{Theorem}[section]

\newtheorem{cor}[thm]{Corollary}
\newtheorem{lem}[thm]{Lemma}

\theoremstyle{definition}

\newtheorem{rem}[thm]{Remark}

\newcommand{\Rn}{\mathbb R^{n}}

\newcommand\norm[1]{\left\lVert#1\right\rVert}

\def\e[#1]{{\textrm{e}}^{#1}}

\newcommand{\diam}{\operatorname{diam}}
\newcommand{\dist}{\operatorname{dist}}

\allowdisplaybreaks[1]
\begin{document}

\title[Sharp local gradient stability of the $L^p$-Poincar\'e inequality]
{On the best local constant in sharp gradient stability for the
$L^p$-Poincar\'e inequality}

 \author[N. Yessirkegenov]{Nurgissa Yessirkegenov}
\address{
  Nurgissa Yessirkegenov:
  \endgraf
  KIMEP University, Almaty, Kazakhstan
     \endgraf
  {\it E-mail address} {\rm nurgissa.yessirkegenov@gmail.com}
  }

  \author[A. Zhangirbayev]{Amir Zhangirbayev}
\address{
  Amir Zhangirbayev:
 \endgraf
   SDU University, Kaskelen, Kazakhstan
  \endgraf
  and 
  \endgraf
  Institute of Mathematics and Mathematical Modeling, Kazakhstan
   \endgraf
  {\it E-mail address} {\rm
amir.zhangirbayev@gmail.com}
  }

\thanks{This research is funded by the Committee of Science of the Ministry of Science and Higher Education of the Republic of Kazakhstan (Grant No. AP32723635).}

\keywords{Poincar\'e inequality, gradient stability, local stability constant, convexity inequality}
\subjclass[2020]{35P30, 35J92, 35P15, 46E35}

\begin{abstract}
In this paper, we determine the best local constant for the gradient 
stability of the $L^p$-Poincar\'e inequality for $p>2$ on bounded 
domains with connected $C^2$ boundary. More precisely, we consider 
the stability inequality
\begin{align*}
\|\nabla u\|_{L^p(\Omega)}^p-\lambda_1\|u\|_{L^p(\Omega)}^p
\geq c\inf_{a\in\mathbb R}
\|\nabla(u-au_1)\|_{L^p(\Omega)}^p,
\end{align*}
where $\lambda_1$ and $u_1$ are the first Dirichlet eigenvalue 
and a corresponding positive eigenfunction of the $p$-Laplacian, 
respectively. We show that
\begin{align*}
c_{\mathrm{loc}}(p)=c_{\mathrm{deg}}(p)
=(p-1)(1+r_0)^{2-p},
\end{align*}
where $r_0>1$ is the unique root of
$r_0^{p-1}-(p-1)r_0-(p-2)=0$ and $c_{\mathrm{deg}}(p)$ 
is the sharp constant in the convexity inequality
\begin{align*}
|\xi+\eta|^p
\geq |\xi|^p+p|\xi|^{p-2}\xi\cdot\eta
+c_{\mathrm{deg}}(p)|\eta|^p
\end{align*}
for all $\xi,\eta\in\mathbb R^n$. Interestingly, $c_{\mathrm{loc}}(p)$ is independent of the domain, which is in contrast to the linear case $p=2$. This means that it is discontinuous from the right at $p=2$.
\end{abstract}

\maketitle

\section{Introduction}\label{sec introduction}

The analysis of a sharp functional inequality usually starts with two problems,
namely finding its best constant and describing all functions for which equality
holds. Once these are solved, the next step is to combine the inequality and
its optimizers into a single quantitative statement. Specifically, if the gap between
the two sides of the sharp inequality is small, how close must the function be to an
optimizer? Bounds that quantify this closeness in terms of the
deficit are known as stability estimates, i.e. inequalities of the form
\begin{align*}
\delta(u)\geq c\dist(u,\mathcal{M})^{\gamma},
\end{align*}
where $\delta(u)\geq0$ is the deficit, that is, the (possibly normalized) difference
between the two sides of the sharp inequality, $\mathcal{M}$ is the set of optimizers,
$\dist(u,\mathcal{M})$ is the distance from $u$ to $\mathcal{M}$ in a suitable norm,
$\gamma>0$ is the stability exponent and $c>0$ is the stability constant.

The stability problem was first posed by Brezis and Lieb \cite{brezis1985sobolev}
for the Sobolev inequality
\begin{align}\label{eq sobolev}
\norm{\nabla f}_{L^2(\Rn)}^2\geq S_n\norm{f}_{L^{2^*}(\Rn)}^2,
\qquad 2^*:=\frac{2n}{n-2},\quad n\geq3,
\end{align}
where $S_n$ is the best constant. The optimizers of \eqref{eq sobolev} are the
Aubin-Talenti bubbles \cite{aubin1976problemes, talenti1976best} and they form an
$(n+2)$-dimensional manifold $\mathcal{M}$. In their seminal work
\cite{bianchi1991note}, Bianchi and Egnell solved this problem. They proved that
there exists a constant $c>0$, depending only on $n$, such that
\begin{align}\label{eq bianchi egnell}
\norm{\nabla f}_{L^2(\Rn)}^2-S_n\norm{f}_{L^{2^*}(\Rn)}^2
\geq c\inf_{g\in\mathcal{M}}\norm{\nabla(f-g)}_{L^2(\Rn)}^2
\end{align}
for all $f\in\dot{W}^{1,2}(\Rn)$. Here, both the distance and the exponent $2$ are
optimal.

Since then, stability has been studied for many other functional and geometric inequalities. Among the most celebrated results in geometry are the sharp quantitative
isoperimetric inequality of Fusco, Maggi and Pratelli \cite{fusco2008sharp} and its anisotropic version by Figalli, Maggi and Pratelli \cite{figalli2010mass}, the sharp
quantitative Faber-Krahn inequality of Brasco, De Philippis and Velichkov
\cite{brasco2015faber} and the stability of the Brunn-Minkowski inequality
\cite{figalli2017quantitative, figalli2023sharp, vanhintum2024sharp}. On the functional side, stability was established for Gagliardo-Nirenberg-Sobolev and
Hardy-Littlewood-Sobolev inequalities \cite{carlen2013stability, carlen2017duality}, the Gaussian
logarithmic Sobolev inequality \cite{dolbeault2025sharp} (see also
\cite{fathi2016quantitative})
and the Caffarelli-Kohn-Nirenberg inequality
\cite{wei2022stability, frank2024degenerate}.

Although the stability of inequalities is an interesting mathematical problem on its own, it has a wide range of applications. In fact, the sharp quantitative isoperimetric inequality and its anisotropic version \cite{fusco2008sharp, figalli2010mass} play a
central role in the analysis of the equilibrium shapes of small liquid drops and crystals \cite{figalli2011shape, figalli2011quantitative}. Stability estimates also give
rates of convergence to equilibrium for the critical mass Keller-Segel equation \cite{carlen2013stability} and for fast diffusion equations
\cite{bonforte2025stability}.

Once a stability estimate is established, two further questions naturally arise. What is the optimal exponent and what is the best constant? While the optimal exponent is now well understood for many
inequalities \cite{bianchi1991note, fusco2008sharp, brasco2015faber, figalli2022sharp,
frank2022degenerate, figalli2023sharp, yessirkegenov2026explicit}, much less is
known about the best constant, even for the Sobolev inequality. One of the reasons behind it is that
most stability estimates, starting with \cite{bianchi1991note}, rely on a compactness
argument. It goes back to the concentration-compactness principle of Lions
\cite{lions1985concentration} (see also \cite{struwe2008variational}), which shows that functions with a small Sobolev deficit must be close to the set of optimizers. Such an argument proves that a positive stability constant exists but gives no information on its size. This gave rise to several constructive approaches that provide explicit bounds on the best stability constant \cite{dolbeault2021functional, bonforte2023constructive, chen2024stability,
brigati2024logarithmic, brigati2024stability, chen2025optimal, dolbeault2025sharp,
chen2026optimal, chen2025asymptotically, bonforte2025stability}.

Let us first consider the $L^2$-Sobolev inequality. Let
$c_{\mathrm{BE}}(n)$ denote the largest constant $c$ for which
\eqref{eq bianchi egnell} holds and let $c_{\mathrm{BE}}^{\mathrm{loc}}(n)$ denote
the best local constant. The latter refers to the value of the same infimum restricted to functions
approaching $\mathcal{M}$. The proof in \cite{bianchi1991note} combines a spectral
analysis near $\mathcal{M}$ with a compactness argument. In \cite[Lemma~1]{bianchi1991note}, Bianchi and Egnell showed that
$c_{\mathrm{BE}}^{\mathrm{loc}}(n)=1-\lambda_2/\lambda_3$, where $\lambda_2<\lambda_3$
are the second and the third eigenvalues of the weighted problem
$-\Delta v=\lambda U^{4/(n-2)}v$ linearized at an optimizer $U$. After stereographic
projection, these eigenvalues correspond to spherical harmonics of degree one and two,
which gives
\begin{align}\label{eq sobolev local constant}
c_{\mathrm{BE}}^{\mathrm{loc}}(n)=1-\frac{n}{n+4}=\frac{4}{n+4}.
\end{align}
The method was extended to higher order and fractional Sobolev inequalities by Lu and
Wei \cite{lu2000sobolev}, Bartsch, Weth and Willem \cite{bartsch2003sobolev} and Chen,
Frank and Weth \cite{chen2013remainder}. In the fractional setting, the best local
constant was computed explicitly in \cite[Proposition~2]{chen2013remainder}, and it
reduces to \eqref{eq sobolev local constant} for the first order case (see also the
lecture notes of Frank \cite{frank2023sharp}). 

Major progress in the study of the Bianchi-Egnell constant was made by K\"onig
\cite{konig2023sharp}, who proved the strict inequality
\begin{align*}
c_{\mathrm{BE}}(n)<c_{\mathrm{BE}}^{\mathrm{loc}}(n)=\frac{4}{n+4},
\end{align*}
so the global constant is not determined by the behavior near $\mathcal{M}$. In other
words, minimizing sequences for $c_{\mathrm{BE}}(n)$ cannot converge to $\mathcal{M}$.
A second possible loss of compactness comes from two bubbles that do not interact in
the limit. For instance, for two bubbles with the same center and the same mass whose
concentration rates diverge, the Bianchi-Egnell quotient tends to
$2-2^{\frac{n-2}{n}}$. In \cite{konig2025stability}, K\"onig proved that also
\begin{align*}
c_{\mathrm{BE}}(n)<2-2^{\frac{n-2}{n}}
\end{align*}
and showed that these two strict inequalities together are enough to guarantee that
$c_{\mathrm{BE}}(n)$ is attained. Interestingly, $c_{\mathrm{BE}}^{\mathrm{loc}}(n)$ is
smaller than $2-2^{\frac{n-2}{n}}$ for $3\leq n\leq6$ and larger for $n\geq7$, so the
scenario that gives the lower value depends on the dimension. This situation is
reminiscent of the quantitative isoperimetric inequality in the plane. There, the best
constant with respect to the Fraenkel asymmetry is strictly smaller than the one
obtained from the second variation at the disk, and an optimal set exists
\cite{bianchini2017quantitative}. 

The first explicit lower bound was obtained by Dolbeault, Esteban, Figalli, Frank and
Loss \cite{dolbeault2025sharp}. They showed that
\begin{align*}
c_{\mathrm{BE}}(n)\geq\frac{\beta}{n}
\end{align*}
with an explicit constant $\beta>0$ independent of $n$. The dimensional dependence is optimal. However, the exact value of $c_{\mathrm{BE}}(n)$ remains unknown to
this day.

For $1<p<n$, let $S_{n,p}$ be the sharp constant in the $L^p$-Sobolev inequality
\begin{align}\label{eq p sobolev}
\norm{\nabla u}_{L^p(\Rn)}\geq S_{n,p}\norm{u}_{L^{p^*}(\Rn)},
\qquad p^*:=\frac{np}{n-p},
\end{align}
and let $\mathcal{M}_p$ be the manifold of its optimizers. The argument of Bianchi and
Egnell relies on the Hilbert space structure of $\dot{W}^{1,2}(\Rn)$, so the case
$p\neq2$ required new techniques. The first stability result in the full range $1<p<n$ was obtained by Cianchi, Fusco,
Maggi and Pratelli \cite{cianchi2009sharp}, with the distance measured in
$L^{p^*}(\Rn)$. For the endpoint case $p=1$, we refer to
\cite{cianchi2006quantitative, fusco2007sharp, figalli2013sharp}. Gradient stability
was proved by Figalli and Neumayer \cite{figalli2019gradient} for $p\geq2$ and by
Neumayer \cite{neumayer2020note} for all $1<p<n$. Finally, Figalli and Zhang
\cite{figalli2022sharp} found the optimal exponent: for every nonzero
$u\in\dot{W}^{1,p}(\Rn)$,
\begin{align}\label{eq figalli zhang}
\frac{\norm{\nabla u}_{L^p(\Rn)}}{\norm{u}_{L^{p^*}(\Rn)}}-S_{n,p}
\geq c(n,p)\inf_{v\in\mathcal{M}_p}
\left(\frac{\norm{\nabla(u-v)}_{L^p(\Rn)}}
{\norm{\nabla u}_{L^p(\Rn)}}\right)^{\max\{2,p\}},
\end{align}
where $c(n,p)>0$ and the exponent $\max\{2,p\}$ is sharp. Recently, Zhou and Zou
\cite{zhou2026gradient} proved that, for every fixed $p>1$, the best constant in
the corresponding inequality for the normalized $p$-homogeneous deficit is of
order $n^{-1}$, which extends the result of \cite{dolbeault2025sharp} to all $p>1$.

The constants in the $L^p$ case are much less understood, even near the
optimizers. The local estimates in
\cite{figalli2022sharp, zhou2026gradient} give positive lower bounds for
perturbations orthogonal to the tangent space of $\mathcal{M}_p$. To our
knowledge, there is no exact formula for the best local constant that would be the
analogue of \eqref{eq sobolev local constant} for $p\neq2$.

Now that we have given a brief history of the question, we turn to the topic of this
paper. As noted above, the analogue of \eqref{eq sobolev local constant} for $p\neq2$ is not known. However, stability estimates for different inequalities share several common features. For
$L^p$-based inequalities, the optimal exponent is often $\max\{2,p\}$ (compare
\eqref{eq figalli zhang} and \cite{yessirkegenov2026explicit}). Moreover, for both the Sobolev
inequality and the isoperimetric inequality in the plane, the best global constant is
strictly smaller than the best local one and is attained
\cite{konig2023sharp, konig2025stability, bianchini2017quantitative}. Therefore, the
best local constant of one inequality may shed light on the local behavior of others. A natural way to approach the
question above is to study it first for a simpler sharp
inequality in $L^p$ that keeps the nonlinear structure of the problem. The
$L^p$-Poincar\'e inequality on a bounded domain is a good choice. Its optimizers form
a single line, so there are no translations or dilations, and the embedding of
$W_0^{1,p}(\Omega)$ into $L^p(\Omega)$ is compact. At the same time, the linearization
at an optimizer leads to the same kind of degenerate weight $|\nabla u|^{p-2}$ that
appears in the $L^p$-Sobolev inequality for $p>2$. Apart from its own interest, the
best local constant for the $L^p$-Poincar\'e inequality therefore shows which
features of the case $p=2$ persist for $p\neq2$, and it may indicate what to expect for
the $L^p$-Sobolev inequality or others.

Let us recall the setting. Let $1<p<\infty$ and let $\Omega\subset\Rn$, $n\geq2$, be a bounded domain. The
sharp $L^p$-Poincar\'e inequality reads
\begin{align}\label{eq poincare}
\norm{\nabla u}_{L^{p}(\Omega)}^p\geq\lambda_1\norm{u}_{L^{p}(\Omega)}^p
\quad\text{for every }u\in W_0^{1,p}(\Omega),
\end{align}
where
\begin{align*}
\lambda_1=\lambda_1(\Omega,p) := \min_{u\in W_0^{1,p}(\Omega)\setminus\{0\}}
\frac{\norm{\nabla u}_{L^{p}(\Omega)}^p}{\norm{u}_{L^{p}(\Omega)}^p}
\end{align*}
is the first eigenvalue of the Dirichlet $p$-Laplacian. Let $u_1$ be the positive
first eigenfunction with $\norm{u_1}_{L^{p}(\Omega)}=1$. It satisfies
\begin{align}\label{eq weak eigenfunction}
\int_\Omega |\nabla u_1|^{p-2}\nabla u_1\cdot\nabla v\,dx
=\lambda_1\int_\Omega u_1^{p-1}v\,dx
\quad\text{for every }v\in W_0^{1,p}(\Omega).
\end{align}
In particular, $\norm{\nabla u_1}_{L^{p}(\Omega)}^p=\lambda_1$. Since $\lambda_1$ is
simple \cite{anane1987simplicite, lindqvist1990equation}, the optimizers of
\eqref{eq poincare} form the line $\mathbb{R}u_1$.

In the case $p=2$, stability follows easily from the spectral theorem. Let
$\mu_1<\mu_2$ be the first two eigenvalues of the Dirichlet Laplacian. We write
$u=\alpha u_1+w$ with $\int_\Omega u_1w\,dx=0$. Then $\nabla u_1$ and $\nabla w$
are orthogonal in $L^2(\Omega)$ and
\begin{align}\label{eq l2 poincare stability}
\norm{\nabla u}_{L^2(\Omega)}^2-\mu_1\norm{u}_{L^2(\Omega)}^2
&=\norm{\nabla w}_{L^2(\Omega)}^2-\mu_1\norm{w}_{L^2(\Omega)}^2\notag\\
&\geq\left(1-\frac{\mu_1}{\mu_2}\right)
\inf_{a\in\mathbb{R}}\norm{\nabla(u-au_1)}_{L^2(\Omega)}^2,
\end{align}
with equality when $w$ is an eigenfunction for $\mu_2$. For Gaussian measures, the
gradient stability of the $L^2$-Poincar\'e-Wirtinger inequality was studied by Lam,
Lu and Russanov \cite{lam2026stability}, who also treated monomial weights; see
\cite{lam2026log, lam2026poincare} for further results with weights.

The case $p\neq2$ is different. In the Sobolev inequality \eqref{eq p sobolev},
both the sharp constant and the optimizers are explicit. In contrast, no closed
formula for the first eigenvalue $\lambda_1$ or the first eigenfunction $u_1$ is
available for $p\neq2$ and $n\geq2$ in general. Therefore, one has to rely only on qualitative
properties of $\lambda_1$ and $u_1$. A similar difficulty appears for the
Trudinger-Moser inequality, where extremal functions exist but their precise form is
unknown even on the disk (see \cite{andrade2026quantitative} for recent stability results in this setting).

The first result on gradient stability of \eqref{eq poincare} goes back to
Fleckinger-Pell\'e and Tak\'a\v{c} \cite{fleckinger2002improved}. Let $p>2$ and let
$\Omega$ have connected $C^2$ boundary. They proved that there exists a constant
$c>0$, depending on $\Omega$ and $p$, such that
\begin{align}\label{eq fleckinger takac}
\norm{\nabla u}_{L^{p}(\Omega)}^p-\lambda_1\norm{u}_{L^{p}(\Omega)}^p\geq c\left(|u^{\parallel}|^{p-2}\int_\Omega|\nabla u_1|^{p-2}
|\nabla u^{\perp}|^2\,dx
+\int_\Omega|\nabla u^{\perp}|^p\,dx\right)
\end{align}
for all $u\in W_0^{1,p}(\Omega)$, where $u=u^{\parallel}u_1+u^{\perp}$ and
$\int_\Omega u_1u^{\perp}\,dx=0$. In the singular case $1<p<2$, they conjectured in
\cite[Section~8]{fleckinger2002improved} that, if $\Omega$ is a bounded domain with
$C^2$ boundary, then there exists a constant $c>0$, depending on $\Omega$ and $p$,
such that
\begin{align}\label{eq fleckinger takac conjecture}
\norm{\nabla u}_{L^{p}(\Omega)}^p-\lambda_1\norm{u}_{L^{p}(\Omega)}^p\geq c\left(\max\left\{|u^{\parallel}|,
\norm{\nabla u^{\perp}}_{L^p(\Omega)}\right\}\right)^{-(2-p)}
\norm{\nabla u^{\perp}}_{L^p(\Omega)}^2
\end{align}
for all $u\in W_0^{1,p}(\Omega)\setminus\{0\}$.

The first stability estimate with an explicit constant was obtained in
\cite{yessirkegenov2026stability}. Let $p\geq2$ and let $\Omega$ be a bounded convex
domain with smooth boundary. Then, for all $u\in W_0^{1,p}(\Omega)$,
\begin{align}\label{eq lp distance stability}
\norm{\nabla u}_{L^{p}(\Omega)}^p-\lambda_1\norm{u}_{L^{p}(\Omega)}^p
\geq c_{\mathrm{deg}}(p)\left(\frac{\pi_p}{\diam(\Omega)}\right)^p
\inf_{a\in\mathbb{R}}\norm{u-au_1}_{L^p(\Omega)}^p,
\end{align}
where
\begin{align*}
\pi_p:=\frac{2\pi(p-1)^{1/p}}{p\sin(\pi/p)},
\end{align*}
$c_{\mathrm{deg}}(2)=1$ and, for $p>2$, $c_{\mathrm{deg}}(p)$ is the explicit
constant in \eqref{eq main formula} below. In \eqref{eq lp distance stability}, the
distance is measured in $L^p(\Omega)$. Sharp gradient stability with an explicit constant
was then proved in \cite{yessirkegenov2026explicit} for the full range
$1<p<\infty$. Let $\Omega$ be a bounded convex domain and let $\rho>p$ be the unique
solution of
\begin{align}\label{eq rho}
\rho^{p-1}(\rho-p)=\lambda_1\left(\frac{\diam(\Omega)}{\pi_p}\right)^p.
\end{align}
Then, for all $u\in W_0^{1,p}(\Omega)\setminus\{0\}$,
\begin{align}\label{eq explicit gradient stability}
1-\lambda_1\frac{\norm{u}_{L^{p}(\Omega)}^p}{\norm{\nabla u}_{L^{p}(\Omega)}^p}
\geq C_{\Omega,p}\inf_{a\in\mathbb{R}}
\left(\frac{\norm{\nabla(u-au_1)}_{L^p(\Omega)}}
{\norm{\nabla u}_{L^p(\Omega)}}\right)^{\max\{2,p\}},
\end{align}
where
\begin{align*}
C_{\Omega,p}:=\frac{1}{(1+\rho)^{\max\{2,p\}}}\times
\begin{cases}
c_{\mathrm{deg}}(p),&p\geq2,\\
c_{\mathrm{sing}}(p)\left(\dfrac{p-1}{2p-1}\right)^{2-p},&1<p<2,
\end{cases}
\end{align*}
and $c_{\mathrm{sing}}(p)>0$ is an explicit constant depending only on $p$. The
exponent $\max\{2,p\}$ in \eqref{eq explicit gradient stability} is optimal and it is
the same as in \eqref{eq figalli zhang}. Moreover, the conjecture
\eqref{eq fleckinger takac conjecture} of Fleckinger-Pell\'e and Tak\'a\v{c} was
resolved in \cite{yessirkegenov2026explicit} with an explicit constant for convex
domains and without an explicit constant for general bounded domains with $C^2$ boundary.

The results above give the optimal exponent and explicit lower bounds. The natural
next question is the following: \emph{what is the best constant near the
optimizers?}

Let $p>2$ and let $\Omega\subset\Rn$, $n\geq2$, be a bounded domain with connected
$C^2$ boundary. For $u\in W_0^{1,p}(\Omega)$, we define the Poincar\'e deficit and
the gradient distance to the optimizer line by
\begin{align*}
\mathcal{E}(u)&:=\norm{\nabla u}_{L^{p}(\Omega)}^p-\lambda_1\norm{u}_{L^{p}(\Omega)}^p,\\
\mathcal{D}(u)&:=\inf_{a\in\mathbb{R}}\norm{\nabla(u-au_1)}_{L^{p}(\Omega)} .
\end{align*}
The quotient
\begin{align}\label{eq stability quotient}
\mathcal{Q}_p(u):=\frac{\mathcal{E}(u)}{\mathcal{D}(u)^p}
\end{align}
is defined off $\mathbb{R}u_1$ and is homogeneous of degree zero. The best global
and local constants are given by
\begin{align}
c_{\mathrm{glob}}(p)
&:=\inf_{u\in W_0^{1,p}(\Omega)\setminus\mathbb{R}u_1}\mathcal{Q}_p(u),
\label{eq global constant}\\
c_{\mathrm{loc}}(p)
&:=\lim_{\varepsilon\to 0^+}
\inf_{\substack{u\in W_0^{1,p}(\Omega)\\
\norm{\nabla u}_{L^{p}(\Omega)}=1,\ 0<\mathcal{D}(u)<\varepsilon}}
\mathcal Q_p(u).\label{eq local constant}
\end{align}
Equivalently, $c_{\mathrm{loc}}(p)$ is the infimum of the lower limits of
$\mathcal{Q}_p(u_j)$ over sequences satisfying
$\norm{\nabla u_j}_{L^{p}(\Omega)}=1$ and $0<\mathcal{D}(u_j)\to0$. By definition,
$c_{\mathrm{glob}}(p)\leq c_{\mathrm{loc}}(p)$, and \eqref{eq fleckinger takac}
implies that $c_{\mathrm{glob}}(p)>0$.

For $p=2$, the same definitions and \eqref{eq l2 poincare stability} give
\begin{align}\label{eq l2 constants}
c_{\mathrm{glob}}(2)=c_{\mathrm{loc}}(2)=1-\frac{\mu_1}{\mu_2}.
\end{align}
Thus, the two constants coincide and depend on the domain and on the dimension. For
instance, if $\Omega$ is a ball, then
\begin{align*}
c_{\mathrm{glob}}(2)=c_{\mathrm{loc}}(2)
=1-\left(\frac{j_{\frac n2-1,1}}{j_{\frac n2,1}}\right)^2,
\end{align*}
where $j_{\nu,1}$ is the first positive zero of the Bessel function $J_\nu$, and
the right-hand side tends to zero as $n\to\infty$. For $p\neq2$, the exact
relationship between the two constants is not known, and the same is true for the
$L^p$-Sobolev inequality.

In this paper, we determine the exact value of $c_{\mathrm{loc}}(p)$ for every $p>2$.
Our main result (Theorem~\ref{thm local stability}) states that
\begin{align}\label{eq main formula}
c_{\mathrm{loc}}(p)=c_{\mathrm{deg}}(p):=(p-1)(1+r_0)^{2-p},
\end{align}
where $r_0>1$ is the unique root of the equation
\begin{align*}
r^{p-1}-(p-1)r-(p-2)=0
\end{align*}
on $(1,\infty)$. For example, $c_{\mathrm{loc}}(3)=2-\sqrt2$ and
$c_{\mathrm{loc}}(4)=1/3$. We make several comments on this formula.

\begin{itemize}[leftmargin=2em]
\item The constant $c_{\mathrm{loc}}(p)$ is independent of the dimension for every
$p>2$. Moreover, it does not depend on the domain $\Omega$. This is in contrast
with the case $p=2$ in \eqref{eq l2 constants} and with the local constant
\eqref{eq sobolev local constant} for the $L^2$-Sobolev inequality.
\item The formula is explicit although neither $\lambda_1$ nor $u_1$ is known
explicitly.
\item Since $c_{\mathrm{glob}}(p)\leq c_{\mathrm{loc}}(p)$, no constant larger than
$c_{\mathrm{deg}}(p)$ is admissible in the global gradient stability inequality on
any such domain. If $\Omega$ is also convex, then combining \eqref{eq main formula}
with \eqref{eq explicit gradient stability} gives
\begin{align*}
\frac{c_{\mathrm{deg}}(p)}{(1+\rho)^p}\leq c_{\mathrm{glob}}(p)
\leq c_{\mathrm{deg}}(p),
\end{align*}
where $\rho$ is the solution of \eqref{eq rho}.
\item The number $c_{\mathrm{deg}}(p)$ is the best constant in a pointwise convexity
inequality, which we discuss next.
\end{itemize}

Let us describe this inequality in more detail. For $\xi,\eta\in\Rn$, we define the
convexity remainder by
\begin{align}\label{eq convexity remainder}
\mathcal{C}_p(\xi,\eta)
:=|\xi|^p-|\xi-\eta|^p
-p|\xi-\eta|^{p-2}(\xi-\eta)\cdot\eta .
\end{align}
The convexity inequality states that
\begin{align}\label{eq sharp convexity intro}
\mathcal C_p(\xi,\eta)\geq c_{\mathrm{deg}}(p)|\eta|^p,\qquad p>2.
\end{align}
The constant $c_{\mathrm{deg}}(p)$, in \eqref{eq sharp convexity intro}, is sharp and has already appeared in the work of Lim \cite{lim1991some} on best approximation and Xu \cite{xu1991inequalities} on
inequalities in Banach spaces. Its explicit characterization through the root $r_0$ can also be found in the work of G\'ornicki \cite[Lemma~2(c)]{gornicki1993fixed}. The same constant subsequently appears in the study of
uniformly convex spaces and convex functionals \cite[Example~2.9(2)]{kuwae2015resolvent}.

In the context of functional inequalities, Frank and Seiringer
\cite{frank2008non} stated the sharp inequality for complex vectors and applied it
to ground state representations and Hardy inequalities with remainder terms. The
functional $\mathcal{C}_p$ was also used by Cazacu, Krej\v{c}i\v{r}\'ik, Lam and
Laptev \cite{cazacu2024hardy} in their study of Hardy inequalities for magnetic
$p$-Laplacians, where the characterization through $r_0$ was investigated in \cite{huang2025lp}. In \cite{yessirkegenov2026stability,
yessirkegenov2026explicit}, the constant $c_{\mathrm{deg}}(p)$ enters the lower bounds
for the stability constants. The equality \eqref{eq main formula} shows that this
classical convexity coefficient is also the best local constant in gradient
stability for the $L^p$-Poincar\'e inequality.

We now explain the strategy of the proof. Writing $u=u_1+\varphi$, the starting point is the exact
identity
\begin{align}\label{eq strategy identity}
\mathcal{E}(u_1+\varphi)
=\int_\Omega\mathcal{C}_p(\nabla u_1+\nabla\varphi,\nabla\varphi)\,dx
-\lambda_1\int_\Omega\mathcal{C}_p(u_1+\varphi,\varphi)\,dx,
\end{align}
which follows from \eqref{eq weak eigenfunction}; see also
\cite{bobkov2023improved, apseit2025sharp}. Thus, the deficit is the difference
of a gradient remainder and a scalar remainder. By
\eqref{eq sharp convexity intro}, we have
\begin{align*}
\int_\Omega\mathcal{C}_p(\nabla u_1+\nabla\varphi,\nabla\varphi)\,dx
\geq c_{\mathrm{deg}}(p)\norm{\nabla\varphi}_{L^p(\Omega)}^p,
\end{align*}
so $c_{\mathrm{deg}}(p)$ is the natural candidate for the local constant. The
second integral is quadratic in $\varphi$ for small $\varphi$ since
\begin{align*}
\mathcal{C}_p(u_1+\varphi,\varphi)\approx\frac{p(p-1)}{2}u_1^{p-2}\varphi^2.
\end{align*}
In the upper bound, we construct perturbations for which the scalar remainder is
negligible. In the lower bound, we show that the scalar remainder is always
controlled by the part of the gradient remainder that exceeds
$c_{\mathrm{deg}}(p)|\nabla\varphi|^p$.

\emph{Upper bound.} By Lemma~\ref{lem remainder}, with $\xi=\nabla u_1+\nabla\varphi$
and $\eta=\nabla\varphi$, equality in \eqref{eq sharp convexity intro} holds exactly
where
\begin{align*}
\nabla\varphi=0\qquad\text{or}\qquad\nabla\varphi=-(1+r_0)\nabla u_1.
\end{align*}
If the second alternative held everywhere, then
\begin{align*}
u_1+\varphi=-r_0u_1
\end{align*}
would lie on the line of optimizers. We therefore use it only on a thin strip
between two level sets of $u_1$ and keep $\nabla\varphi=0$ elsewhere. More
precisely, we set
\begin{align*}
u_\varepsilon:=u_1-(1+r_0)\min\{(u_1-c)_+,\varepsilon\},
\qquad
S_\varepsilon:=\{x\in\Omega:c<u_1(x)<c+\varepsilon\},
\end{align*}
where $0<c<\max_{\overline\Omega}u_1$. Thus, $u_\varepsilon$ coincides with $u_1$ below the strip $S_\varepsilon$ and
with $u_1-(1+r_0)\varepsilon$ above it, while
\begin{align*}
\nabla u_\varepsilon=-r_0\nabla u_1\qquad\text{in }S_\varepsilon.
\end{align*}
For this choice, equality holds in \eqref{eq sharp convexity intro} at every
point, so
\begin{align*}
\int_\Omega\mathcal{C}_p(\nabla u_\varepsilon,\nabla(u_\varepsilon-u_1))\,dx
=c_{\mathrm{deg}}(p)\norm{\nabla(u_\varepsilon-u_1)}_{L^p(\Omega)}^p.
\end{align*}
This quantity is of order $\varepsilon$ since $\nabla(u_\varepsilon-u_1)$ is of
order one on a strip of width of order $\varepsilon$. On the other hand,
\begin{align*}
|u_\varepsilon-u_1|\leq(1+r_0)\varepsilon,
\end{align*}
and therefore the second integral in \eqref{eq strategy identity} is of order
$\varepsilon^2$. Since $\mathcal{D}(u_\varepsilon)$ is asymptotically equal to
$\norm{\nabla(u_\varepsilon-u_1)}_{L^p(\Omega)}$, we get
\begin{align}\label{eq strategy upper bound}
\lim_{\varepsilon\downarrow0}\mathcal{Q}_p(u_\varepsilon)=c_{\mathrm{deg}}(p).
\end{align}

\emph{Lower bound.} We first consider perturbations $\varphi_j\to0$ in
$W_0^{1,p}(\Omega)$ with
\begin{align*}
\int_\Omega u_1^{p-1}\varphi_j\,dx=0
\end{align*}
and argue by contradiction. Suppose that, for some $\delta>0$,
\begin{align*}
\mathcal{E}(u_1+\varphi_j)\leq\left(c_{\mathrm{deg}}(p)-\delta\right)
\norm{\nabla\varphi_j}_{L^p(\Omega)}^p.
\end{align*}
By Lemma~\ref{lem remainder}, we have
\begin{align*}
\mathcal{C}_p(\nabla u_1+\nabla\varphi_j,\nabla\varphi_j)
\geq c_{\mathrm{deg}}(p)|\nabla\varphi_j|^p
\end{align*}
at every point. Where $|\nabla\varphi_j|$ is small compared with $|\nabla u_1|$,
Lemma~\ref{lem taylor} improves this to
\begin{align*}
\mathcal{C}_p(\nabla u_1+\nabla\varphi_j,\nabla\varphi_j)
\gtrsim c_{\mathrm{deg}}(p)|\nabla\varphi_j|^p
+\frac p2\langle\mathcal{A}(\nabla u_1)\nabla\varphi_j,\nabla\varphi_j\rangle.
\end{align*}
By the same lemma, up to small errors, we have
\begin{align*}
\lambda_1\int_\Omega\mathcal{C}_p(u_1+\varphi_j,\varphi_j)\,dx
\lesssim\frac{p(p-1)}{2}\lambda_1\int_\Omega u_1^{p-2}\varphi_j^2\,dx.
\end{align*}
Hence, the contradiction assumption forces the weighted spectral inequality
\eqref{eq weighted spectral inequality} to almost fail for $\varphi_j$. We
normalize by setting
\begin{align*}
v_j:=\frac{\varphi_j}{\left(\int_\Omega u_1^{p-2}\varphi_j^2\,dx\right)^{1/2}}.
\end{align*}
The compact embedding of Fleckinger-Pell\'e and Tak\'a\v{c}
\cite{fleckinger2002improved} for the weight $|\nabla u_1|^{p-2}$ gives a nonzero
limit $v$ of $(v_j)$ with equality in \eqref{eq weighted spectral inequality}.
Hence, $v$ is a multiple of $u_1$, which contradicts the orthogonality condition.

Let now $(u_j)$ be an arbitrary sequence with
\begin{align*}
\norm{\nabla u_j}_{L^p(\Omega)}=1,
\qquad
0<\mathcal{D}(u_j)\to0.
\end{align*}
We project onto $\mathbb{R}u_1$. After replacing $u_j$ by $-u_j$ if necessary, we
write
\begin{align*}
u_j=\alpha_j(u_1+\varphi_j),
\qquad
\alpha_j:=\int_\Omega u_1^{p-1}u_j\,dx>0.
\end{align*}
Then $\varphi_j$ satisfies the orthogonality condition and $\nabla\varphi_j\to0$.
Since
\begin{align*}
\mathcal{E}(u_j)=\alpha_j^p\mathcal{E}(u_1+\varphi_j),
\qquad
\mathcal{D}(u_j)\leq\alpha_j\norm{\nabla\varphi_j}_{L^p(\Omega)},
\end{align*}
the bound for orthogonal perturbations gives
\begin{align*}
\liminf_{j\to\infty}\mathcal{Q}_p(u_j)\geq c_{\mathrm{deg}}(p).
\end{align*}

The paper is organized as follows. In Section~\ref{sec preliminaries}, we collect the properties of the convexity
remainder, recall the weighted spectral inequality and state the main result.
Section~\ref{sec proofs} contains the proofs of Lemma~\ref{lem remainder}, Lemma~\ref{lem taylor} and
Theorem~\ref{thm local stability}.

\section{Preliminaries and main results}\label{sec preliminaries}

Throughout the paper, $\mathcal{C}_p$ denotes the convexity remainder
\eqref{eq convexity remainder}. For $n=1$, it is applied to real scalars.
Let $I\in\mathbb R^{n\times n}$ be the identity matrix. For vectors
$a=(a_i)_{i=1}^n$ and $b=(b_i)_{i=1}^n$ in $\mathbb R^n$, the tensor
product $a\otimes b$ denotes the matrix $(a_i b_j)_{i,j=1}^n$.
We write $\langle\cdot,\cdot\rangle$ for the Euclidean inner product
on $\mathbb R^n$. Following \cite[(2.1)-(2.2)]{fleckinger2002improved},
for $a\in\mathbb R^n\setminus\{0\}$ we define
\begin{align}\label{eq linearized matrix definition}
\mathcal{A}(a)
:=|a|^{p-2}\left(I+(p-2)\frac{a\otimes a}{|a|^2}\right).
\end{align}
We set $\mathcal{A}(0):=0\in\mathbb R^{n\times n}$. Recall that $p>2$.
For $a\neq0$, the matrix $\mathcal{A}(a)$ is symmetric and positive
definite. The normalized matrix $|a|^{2-p}\mathcal{A}(a)$ has eigenvalue
$p-1$ in the direction of $a$ and eigenvalue $1$ in every direction
orthogonal to $a$. Consequently, for all
$a,v\in\mathbb R^n\setminus\{0\}$,
\begin{align*}
1=\min\{1,p-1\}
\leq\frac{\langle\mathcal{A}(a)v,v\rangle}{|a|^{p-2}|v|^2}
\leq\max\{1,p-1\}=p-1.
\end{align*}
Moreover, $\mathcal{A}(a)=D(|a|^{p-2}a)$.
For real scalars, the same notation gives
$\mathcal{A}(s):=(p-1)|s|^{p-2}$.

\begin{lem}\label{lem remainder}
Let $p>2$, $n\geq1$ and $r_0>1$ be the unique root of
\begin{align}\label{eq r0 equation}
r^{p-1}-(p-1)r-(p-2)=0,
\end{align}
and set
\begin{align*}
c_{\mathrm{deg}}(p):=(p-1)(1+r_0)^{2-p}.
\end{align*}
Then, for all $\xi,\eta\in\mathbb{R}^n$, we have 
\begin{align}\label{eq lemma remainder inequality}
\mathcal{C}_p(\xi,\eta)\geq c_{\mathrm{deg}}(p)|\eta|^p,
\end{align}
where the constant $c_{\mathrm{deg}}(p)$ is sharp and equality holds if and only if $\eta=0$ or
$\xi=\dfrac{r_0}{1+r_0}\eta$.
\end{lem}

\begin{lem}\label{lem taylor}
For every $\vartheta\in(0,1)$ there exist
$\tau\in(0,1/2)$ and $c_\vartheta>0$ such that
\begin{align}
\mathcal{C}_p(\xi+\eta,\eta)-c_{\mathrm{deg}}(p)|\eta|^p
&\geq \frac{p(1-\vartheta)}{2}\langle\mathcal{A}(\xi)\eta,\eta\rangle
&&\text{if }|\eta|\leq\tau|\xi|,\label{eq taylor vector lower}\\
\mathcal{C}_p(\xi+\eta,\eta)
&\leq \frac{(1+\vartheta)p(p-1)}{2}\xi^{p-2}\eta^2
      +c_\vartheta|\eta|^p
&&\text{if }\xi\geq0,\ \eta\in\mathbb R .\label{eq taylor scalar upper}
\end{align}
\end{lem}

Under the assumptions on $\Omega$, we have
$u_1\in C^{1,\beta}(\overline{\Omega})$ for some $\beta>0$
\cite{lieberman1988boundary}.
Let $\mathcal{H}_{u_1}$ denote the completion of $W_0^{1,p}(\Omega)$ in the norm
\begin{align*}
\norm{v}_{\mathcal{H}_{u_1}}^2
:=\int_\Omega |\nabla u_1|^{p-2}|\nabla v|^2\,dx.
\end{align*}
The embedding $\mathcal{H}_{u_1}\hookrightarrow L^2(\Omega)$ is compact
\cite[Section~3.1 and Lemma~4.2]{fleckinger2002improved}. Moreover, the
quadratic form satisfies
\begin{align}\label{eq weighted spectral inequality}
\int_\Omega\langle\mathcal{A}(\nabla u_1)\nabla v,\nabla v\rangle\,dx
\geq(p-1)\lambda_1\int_\Omega u_1^{p-2}v^2\,dx
\quad\text{for every }v\in\mathcal{H}_{u_1},
\end{align}
with equality precisely for $v\in\mathbb{R}u_1$
\cite[Lemma~4.1 and Proposition~4.3]{fleckinger2002improved}.
The connectedness of $\partial\Omega$ supplies the hypothesis for the
equality characterization in \cite[Proposition~4.3]{fleckinger2002improved}.
The integral on the left is understood by continuous extension from
$W_0^{1,p}(\Omega)$. The bound
$\langle\mathcal{A}(x)y,y\rangle\leq(p-1)|x|^{p-2}|y|^2$ makes this extension well defined.

We are now ready to state the main result of the paper. Recall that
$c_{\mathrm{loc}}(p)$ is defined in \eqref{eq local constant}.

\begin{thm}\label{thm local stability}
Let $p>2$ and let $\Omega\subset\mathbb R^n$, $n\geq2$, be a bounded domain
with connected $C^2$ boundary. Then
\begin{align*}
c_{\mathrm{loc}}(p)=c_{\mathrm{deg}}(p)=(p-1)(1+r_0)^{2-p},
\end{align*}
where $r_0>1$ is the unique root of
$r^{p-1}-(p-1)r-(p-2)=0$ on $(1,\infty)$.
\end{thm}

The main result allows us to determine the behavior of
$c_{\mathrm{loc}}(p)$ as $p\to 2^+$. Let us write $r_0=r_0(p)$. Dividing
\eqref{eq r0 equation} with $r=r_0$ by $r_0$, we get
\begin{align*}
\frac{r_0^{p-2}-1}{p-2}=1+\frac{1}{r_0}.
\end{align*}
Since $e^x\geq1+x$ for every $x\in\mathbb R$, taking $x=(p-2)\log r_0$ and
recalling $r_0>1$, we obtain
\begin{align*}
\log r_0\leq\frac{r_0^{p-2}-1}{p-2}=1+\frac{1}{r_0}<2.
\end{align*}
Thus, $1<r_0<e^2$ for every $p>2$, and therefore
\begin{align*}
\lim_{p\to 2^+}c_{\mathrm{loc}}(p)
=\lim_{p\to 2^+}(p-1)(1+r_0)^{2-p}=1.
\end{align*}
On the other hand, $c_{\mathrm{loc}}(2)=1-\mu_1/\mu_2<1$ by
\eqref{eq l2 constants}. This gives the following corollary.

\begin{cor}\label{cor discontinuity}
Let $\Omega\subset\mathbb R^n$, $n\geq2$, be a bounded domain with connected
$C^2$ boundary. Then
\begin{align*}
\lim_{p\to 2^+}c_{\mathrm{loc}}(p)=1>1-\frac{\mu_1}{\mu_2}=c_{\mathrm{loc}}(2).
\end{align*}
In particular, the best local constant is discontinuous at $p=2$.
\end{cor}

\Needspace{8\baselineskip}
\section{Proofs}\label{sec proofs}

\begin{proof}[\textbf{Proof of Lemma \ref{lem remainder}}]
Let us define
\begin{align}\label{eq kappa definition}
f(\tau):=(1-\tau)^p-\tau^p+p\tau^{p-1},
\quad 0\leq\tau\leq1,
\qquad
\kappa_p:=\min_{0<\tau<1/2}f(\tau).
\end{align}
Frank and Seiringer \cite[(1.13) and (2.13)]{frank2008non} proved the sharp
inequality for complex vectors. In particular, for all $x,y\in\mathbb R^n$,
\begin{align}\label{eq frank seiringer}
|x+y|^p\geq|x|^p+p|x|^{p-2}x\cdot y+\kappa_p|y|^p.
\end{align}
Choosing $x:=\xi-\eta$ and $y:=\eta$ in \eqref{eq frank seiringer} and recalling
\eqref{eq convexity remainder}, we obtain
\begin{align*}
\mathcal{C}_p(\xi,\eta)\geq\kappa_p|\eta|^p.
\end{align*}
It remains to compute $\kappa_p$. For $\tau\in(0,1/2)$, let us set
\begin{align*}
r:=\frac{1-\tau}{\tau}\in(1,\infty),
\qquad
\frac1\tau=1+r.
\end{align*}
Differentiating $f$, we get
\begin{align}\label{eq f derivative}
f'(\tau)
&=p\left(-(1-\tau)^{p-1}-\tau^{p-1}+(p-1)\tau^{p-2}\right)\notag\\
&=-p\tau^{p-1}\left(r^{p-1}+1-(p-1)(1+r)\right)
=-p\tau^{p-1}g(r),
\end{align}
where
\begin{align}\label{eq g definition}
g(r):=r^{p-1}-(p-1)r-(p-2),
\qquad r>0.
\end{align}
By \eqref{eq g definition},
\begin{align*}
g(1)=-2(p-2)<0,
\qquad
g'(r)=(p-1)\left(r^{p-2}-1\right)>0
\quad\text{for }r>1,
\end{align*}
and $g(r)\to\infty$ as $r\to\infty$. Hence, $g$ has a unique zero $r_0$ on
$(1,\infty)$, which is the root in \eqref{eq r0 equation}. Moreover, $g<0$ on
$(1,r_0)$ and $g>0$ on $(r_0,\infty)$. Let us set
\begin{align*}
\tau_0:=\frac{1}{1+r_0}\in\left(0,\frac12\right).
\end{align*}
Since $r$ decreases as $\tau$ increases, \eqref{eq f derivative} gives $f'<0$ on
$(0,\tau_0)$ and $f'>0$ on $(\tau_0,1/2)$. Therefore, $\tau_0$ is the unique
minimizer of $f$ on $(0,1/2)$. Multiplying $g(r_0)=0$ by $r_0$, we obtain
\begin{align*}
r_0^p=(p-1)r_0^2+(p-2)r_0,
\end{align*}
and hence
\begin{align}\label{eq kappa value}
\kappa_p=f(\tau_0)
&=\frac{r_0^p-1+p(1+r_0)}{(1+r_0)^p}\notag\\
&=\frac{(p-1)(1+r_0)^2}{(1+r_0)^p}
=c_{\mathrm{deg}}(p).
\end{align}
The same equation for $r_0$ also appears in \cite[Theorem~6 and (7)]{huang2025lp}.
This proves \eqref{eq lemma remainder inequality}. Since $f$ is continuous on
$[0,\tau_0]$ with $f(0)=1$ and $f'<0$ on $(0,\tau_0)$, we also have
\begin{align}\label{eq cdeg less than one}
c_{\mathrm{deg}}(p)=f(\tau_0)<f(0)=1.
\end{align}

We now turn to the cases of equality. If $\eta=0$, then both sides of
\eqref{eq lemma remainder inequality} vanish by \eqref{eq convexity remainder}.
Let now $\eta\neq0$ and suppose that equality holds in
\eqref{eq lemma remainder inequality}. By \eqref{eq lemma remainder inequality},
the function
\begin{align*}
\zeta\mapsto\mathcal{C}_p(\zeta,\eta)-c_{\mathrm{deg}}(p)|\eta|^p
\end{align*}
is nonnegative on $\mathbb R^n$ and vanishes at $\zeta=\xi$. Since $p>2$ and
$\mathcal{A}(a)=D(|a|^{p-2}a)$, this function is continuously differentiable, and
differentiating \eqref{eq convexity remainder} with respect to $\xi$ gives
\begin{align*}
\nabla_\xi\mathcal{C}_p(\xi,\eta)
=p|\xi|^{p-2}\xi-p|\xi-\eta|^{p-2}(\xi-\eta)-p\mathcal{A}(\xi-\eta)\eta.
\end{align*}
This gradient vanishes at the minimum point $\xi$, so that
\begin{align}\label{eq remainder gradient}
|\xi|^{p-2}\xi-|\xi-\eta|^{p-2}(\xi-\eta)=\mathcal{A}(\xi-\eta)\eta.
\end{align}
Suppose that $\xi$ and $\eta$ are linearly independent. Then $\xi-\eta\neq0$, and
\eqref{eq linearized matrix definition} gives
\begin{align*}
\mathcal{A}(\xi-\eta)\eta
=|\xi-\eta|^{p-2}\eta
+(p-2)|\xi-\eta|^{p-4}\left((\xi-\eta)\cdot\eta\right)(\xi-\eta).
\end{align*}
Substituting this into \eqref{eq remainder gradient} and using
$(\xi-\eta)+\eta=\xi$, we obtain
\begin{align*}
\left(|\xi|^{p-2}-|\xi-\eta|^{p-2}\right)\xi
=(p-2)|\xi-\eta|^{p-4}\left((\xi-\eta)\cdot\eta\right)(\xi-\eta).
\end{align*}
The vectors $\xi$ and $\xi-\eta$ are also linearly independent. Since $p>2$,
both coefficients vanish, that is,
\begin{align*}
|\xi|=|\xi-\eta|,
\qquad
(\xi-\eta)\cdot\eta=0.
\end{align*}
But then
\begin{align*}
|\xi|^2
&=|\xi-\eta|^2+2(\xi-\eta)\cdot\eta+|\eta|^2\\
&=|\xi|^2+|\eta|^2,
\end{align*}
which contradicts $\eta\neq0$. Hence, $\xi$ and $\eta$ are linearly dependent.
Since $\eta\neq0$, there exists $t\in\mathbb R$ such that $\xi=t\eta$. For $s\in\mathbb R$, let us set
\begin{align}\label{eq scalar remainder}
k(s):=\frac{\mathcal{C}_p(s\eta,\eta)}{|\eta|^p}
=|s|^p-|s-1|^p-p|s-1|^{p-2}(s-1),
\end{align}
where the second equality follows from \eqref{eq convexity remainder} and
homogeneity. Taylor's formula with integral remainder gives
\begin{align}\label{eq scalar remainder taylor}
k(s)=p(p-1)\int_0^1\sigma|s-\sigma|^{p-2}\,d\sigma.
\end{align}
If $s\leq0$, then $|s-\sigma|\geq\sigma$ for $0\leq\sigma\leq1$, and
\eqref{eq scalar remainder taylor} gives
\begin{align*}
k(s)\geq p(p-1)\int_0^1\sigma^{p-1}\,d\sigma=p-1>1.
\end{align*}
If $s\geq1$, then $|s-\sigma|\geq1-\sigma$ for $0\leq\sigma\leq1$, and
\eqref{eq scalar remainder taylor} gives
\begin{align*}
k(s)\geq p(p-1)\int_0^1\sigma(1-\sigma)^{p-2}\,d\sigma=1.
\end{align*}
Since $k(t)=c_{\mathrm{deg}}(p)$, \eqref{eq cdeg less than one} forces
$0<t<1$. On this interval, \eqref{eq scalar remainder} reads
\begin{align}\label{eq scalar remainder interval}
k(s)=s^p-(1-s)^p+p(1-s)^{p-1},
\qquad 0<s<1.
\end{align}
By \eqref{eq lemma remainder inequality}, $k\geq c_{\mathrm{deg}}(p)$ on
$\mathbb R$. Hence, $t$ is a minimum point of $k$ on $(0,1)$, and
\eqref{eq scalar remainder interval} gives
\begin{align*}
k'(t)=p\left(t^{p-1}+(1-t)^{p-1}-(p-1)(1-t)^{p-2}\right)=0.
\end{align*}
Let us set
\begin{align*}
r:=\frac{t}{1-t}>0,
\qquad
\frac{1}{1-t}=1+r.
\end{align*}
Dividing $k'(t)=0$ by $p(1-t)^{p-1}$, we get
\begin{align*}
r^{p-1}+1-(p-1)(1+r)=0,
\end{align*}
that is, $g(r)=0$ by \eqref{eq g definition}. For $0<r\leq1$, we have
$r^{p-1}\leq r$, and therefore
\begin{align*}
g(r)\leq r-(p-1)r-(p-2)=-(p-2)(r+1)<0.
\end{align*}
Thus, $r>1$, and since $r_0$ is the unique zero of $g$ on $(1,\infty)$, we
obtain $r=r_0$. Consequently,
\begin{align*}
t=\frac{r_0}{1+r_0},
\qquad
\xi=\frac{r_0}{1+r_0}\eta.
\end{align*}
Conversely, comparing \eqref{eq scalar remainder interval} with
\eqref{eq kappa definition}, we have $k(s)=f(1-s)$ for $0<s<1$. For
$t=r_0/(1+r_0)$, we have $1-t=\tau_0$, and \eqref{eq kappa value} gives
\begin{align*}
\frac{\mathcal{C}_p(t\eta,\eta)}{|\eta|^p}
=k(t)=f(\tau_0)=c_{\mathrm{deg}}(p).
\end{align*}
Thus, equality holds in \eqref{eq lemma remainder inequality} for
$\xi=\frac{r_0}{1+r_0}\eta$. Since $\eta\neq0$ is arbitrary, the constant
$c_{\mathrm{deg}}(p)$ is sharp.
\end{proof}

\begin{proof}[\textbf{Proof of Lemma \ref{lem taylor}}]
We first prove \eqref{eq taylor vector lower}. Let $\xi\neq0$ and $|\eta|\leq|\xi|/2$. Every point on the segment
from $\xi$ to $\xi+\eta$ satisfies
\begin{align*}
\frac{|\xi|}{2}\leq|\xi+\sigma\eta|\leq\frac{3|\xi|}{2}
\qquad\text{for }0\leq\sigma\leq1.
\end{align*}
On this region the first
derivative of $\mathcal{A}$ has norm at most $C|\xi|^{p-3}$ by
homogeneity and smoothness away from the origin. The integral form of
Taylor's formula gives
\begin{align}\label{eq taylor integral representation}
\mathcal{C}_p(\xi+\eta,\eta)
=p\int_0^1(1-\sigma)\langle\mathcal{A}(\xi+\sigma\eta)\eta,\eta\rangle\,d\sigma.
\end{align}
Since
\begin{align*}
\int_0^1(1-\sigma)\,d\sigma=\frac12,
\end{align*}
we also have
\begin{align*}
\frac p2\langle\mathcal{A}(\xi)\eta,\eta\rangle
=p\int_0^1(1-\sigma)\langle\mathcal{A}(\xi)\eta,\eta\rangle\,d\sigma.
\end{align*}
Subtracting this identity from \eqref{eq taylor integral representation} gives
\begin{align}
&\mathcal{C}_p(\xi+\eta,\eta)
-\frac p2\langle\mathcal{A}(\xi)\eta,\eta\rangle=p\int_0^1(1-\sigma)
\left\langle
\left(\mathcal{A}(\xi+\sigma\eta)-\mathcal{A}(\xi)\right)\eta,\eta
\right\rangle\,d\sigma.\label{eq taylor error identity}
\end{align}
The derivative bound and the fundamental theorem of calculus imply
\begin{align}
\norm{\mathcal{A}(\xi+\sigma\eta)-\mathcal{A}(\xi)}
&=\norm{\int_0^\sigma D\mathcal{A}(\xi+t\eta)[\eta]\,dt}\notag\\
&\leq\int_0^\sigma\norm{D\mathcal{A}(\xi+t\eta)[\eta]}\,dt\notag\\
&\leq C\sigma|\xi|^{p-3}|\eta|,\label{eq taylor matrix increment}
\end{align}
where, for a matrix $M\in\mathbb R^{n\times n}$, we write
\begin{align*}
\norm{M}:=\sup_{|v|=1}|Mv|.
\end{align*}
By \eqref{eq taylor matrix increment} and the Cauchy-Schwarz inequality,
\begin{align*}
\left|
\left\langle
\left(\mathcal{A}(\xi+\sigma\eta)-\mathcal{A}(\xi)\right)\eta,\eta
\right\rangle\right|&\leq
\norm{\mathcal{A}(\xi+\sigma\eta)-\mathcal{A}(\xi)}|\eta|^2\\
&\leq C\sigma|\xi|^{p-3}|\eta|^3.
\end{align*}
Inserting this bound into \eqref{eq taylor error identity} and integrating yields
\begin{align}
\left|\mathcal{C}_p(\xi+\eta,\eta)
-\frac p2\langle\mathcal{A}(\xi)\eta,\eta\rangle\right|&\leq pC|\xi|^{p-3}|\eta|^3
\int_0^1\sigma(1-\sigma)\,d\sigma\notag\\
&=\frac{pC}{6}|\xi|^{p-3}|\eta|^3
\leq C|\xi|^{p-3}|\eta|^3\label{eq taylor absolute error}
\end{align}
after absorbing the fixed factor $p/6$ into the constant.
The lower side of the absolute-value estimate \eqref{eq taylor absolute error} gives
\begin{align*}
\mathcal{C}_p(\xi+\eta,\eta)
-\frac p2\langle\mathcal{A}(\xi)\eta,\eta\rangle
&\geq-C|\xi|^{p-3}|\eta|^3,
\end{align*}
and hence
\begin{align}\label{eq taylor lower expansion}
\mathcal{C}_p(\xi+\eta,\eta)
\geq\frac p2\langle\mathcal{A}(\xi)\eta,\eta\rangle
-C|\xi|^{p-3}|\eta|^3.
\end{align}
We also observe that if $|\eta|\leq\tau|\xi|$, then
\begin{align}
C|\xi|^{p-3}|\eta|^3+c_{\mathrm{deg}}(p)|\eta|^p\leq\left(C\tau+c_{\mathrm{deg}}(p)\tau^{p-2}\right)|\xi|^{p-2}|\eta|^2.
\label{eq taylor combined errors}
\end{align}
Since $p>2$, we may choose $\tau\in(0,1/2)$ so that
\begin{align}\label{eq taylor tau choice}
C\tau+c_{\mathrm{deg}}(p)\tau^{p-2}\leq\frac{p\vartheta}{2}.
\end{align}
Subtracting $c_{\mathrm{deg}}(p)|\eta|^p$ from both sides of
\eqref{eq taylor lower expansion} gives
\begin{align}
\mathcal{C}_p(\xi+\eta,\eta)-c_{\mathrm{deg}}(p)|\eta|^p \geq\frac p2\langle\mathcal{A}(\xi)\eta,\eta\rangle-\left(C|\xi|^{p-3}|\eta|^3+c_{\mathrm{deg}}(p)|\eta|^p\right).
\label{eq taylor subtracted lower}
\end{align}
The expression in parentheses is the total error. By
\eqref{eq taylor combined errors} and \eqref{eq taylor tau choice},
\begin{align}
C|\xi|^{p-3}|\eta|^3+c_{\mathrm{deg}}(p)|\eta|^p&\leq\left(C\tau+c_{\mathrm{deg}}(p)\tau^{p-2}\right)
|\xi|^{p-2}|\eta|^2\notag\\
&\leq\frac{p\vartheta}{2}|\xi|^{p-2}|\eta|^2.
\label{eq taylor absorbed error}
\end{align}
To compare the total error with the quadratic term, we recall the lower bound
\begin{align}\label{eq taylor quadratic lower}
\langle\mathcal{A}(\xi)\eta,\eta\rangle\geq|\xi|^{p-2}|\eta|^2.
\end{align}
Substituting \eqref{eq taylor absorbed error} into
\eqref{eq taylor subtracted lower} and then applying
\eqref{eq taylor quadratic lower}, we obtain
\begin{align*}
\mathcal{C}_p(\xi+\eta,\eta)-c_{\mathrm{deg}}(p)|\eta|^p
&\geq\frac p2\langle\mathcal{A}(\xi)\eta,\eta\rangle
-\frac{p\vartheta}{2}|\xi|^{p-2}|\eta|^2\\
&\geq\frac{p(1-\vartheta)}{2}
\langle\mathcal{A}(\xi)\eta,\eta\rangle.
\end{align*}
If $\xi=0$, the condition $|\eta|\leq\tau|\xi|$ forces $\eta=0$,
and \eqref{eq taylor vector lower} is immediate. Next, we prove \eqref{eq taylor scalar upper}. Taylor expansion at $1$ gives
\begin{align*}
\mathcal{C}_p(1+t,t)
=\frac{p(p-1)}{2}t^2+o(t^2)
\qquad\text{as }t\to0.
\end{align*}
Hence, there exists $\delta>0$ such that
\begin{align}\label{eq taylor scalar small}
\mathcal{C}_p(1+t,t)\leq\frac{(1+\vartheta)p(p-1)}2t^2
\qquad\text{if }|t|\leq\delta.
\end{align}
If $|t|>\delta$, the definition of the remainder and the triangle
inequality give
\begin{align*}
\mathcal{C}_p(1+t,t)
=|1+t|^p-1-pt
\leq(1+|t|)^p+p|t|.
\end{align*}
In addition,
\begin{align*}
1+|t|&\leq(1+\delta^{-1})|t|,\\
|t|&\leq\delta^{1-p}|t|^p.
\end{align*}
It follows that
\begin{align}\label{eq taylor scalar large}
\mathcal{C}_p(1+t,t)
\leq \left((1+\delta^{-1})^p+p\delta^{1-p}\right)|t|^p .
\end{align}
It remains to transfer \eqref{eq taylor scalar small} and
\eqref{eq taylor scalar large} from the base point $1$ to an arbitrary
$\xi>0$. Let us set
\begin{align*}
t:=\frac{\eta}{\xi},
\qquad |t|=\frac{|\eta|}{\xi}.
\end{align*}
Homogeneity gives
\begin{align*}
\mathcal{C}_p(\xi+\eta,\eta)
=\xi^p\mathcal{C}_p(1+t,t).
\end{align*}
Now we apply \eqref{eq taylor scalar small} when $|t|\leq\delta$, equivalently
$|\eta|/\xi\leq\delta$, and \eqref{eq taylor scalar large} when
$|t|>\delta$, equivalently $|\eta|/\xi>\delta$.
After multiplication by $\xi^p$, these estimates yield
\eqref{eq taylor scalar upper} for $\xi>0$.
At $\xi=0$, we have
\begin{align*}
\mathcal{C}_p(\eta,\eta)=|\eta|^p.
\end{align*}
Thus, \eqref{eq taylor scalar small} and \eqref{eq taylor scalar large},
together with the case $\xi=0$, establish \eqref{eq taylor scalar upper} with
\begin{align*}
c_\vartheta:=\max\left\{1,(1+\delta^{-1})^p+p\delta^{1-p}\right\}
\end{align*}
and the proof is complete.
\end{proof}

\begin{proof}[\textbf{Proof of Theorem \ref{thm local stability}}]

\vspace{1mm}
\noindent\textbf{(i) Upper bound.} We first prove that $c_{\mathrm{loc}}(p)\leq c_{\mathrm{deg}}(p)$.
By the definition of the local constant, it suffices to construct a family
approaching the optimizer line whose quotient tends to $c_{\mathrm{deg}}(p)$ and then normalize its gradient norm. 

Let $\varphi\in W_0^{1,p}(\Omega)$. By the definition of the convexity
remainder, we have
\begin{align*}
\norm{\nabla(u_1+\varphi)}_{L^{p}(\Omega)}^p
&=\norm{\nabla u_1}_{L^{p}(\Omega)}^p
+p\int_\Omega |\nabla u_1|^{p-2}\nabla u_1\cdot\nabla\varphi\,dx\\
&\quad+\int_\Omega\mathcal{C}_p
(\nabla u_1+\nabla\varphi,\nabla\varphi)\,dx,
\end{align*}
and the positivity of $u_1$ in $\Omega$ gives
\begin{align*}
\norm{u_1+\varphi}_{L^{p}(\Omega)}^p
&=\norm{u_1}_{L^{p}(\Omega)}^p+p\int_\Omega u_1^{p-1}\varphi\,dx
+\int_\Omega\mathcal{C}_p(u_1+\varphi,\varphi)\,dx.
\end{align*}
The constant terms cancel because
$\norm{\nabla u_1}_{L^{p}(\Omega)}^p=\lambda_1\norm{u_1}_{L^{p}(\Omega)}^p$.
Moreover, testing \eqref{eq weak eigenfunction} with $\varphi$ gives
\begin{align*}
p\int_\Omega |\nabla u_1|^{p-2}\nabla u_1\cdot\nabla\varphi\,dx
-p\lambda_1\int_\Omega u_1^{p-1}\varphi\,dx=0.
\end{align*}
Subtracting $\lambda_1$ times the scalar expansion from the gradient
expansion therefore yields the exact identity
\begin{align}
\mathcal{E}(u_1+\varphi)
&=\norm{\nabla(u_1+\varphi)}_{L^{p}(\Omega)}^p
-\lambda_1\norm{u_1+\varphi}_{L^{p}(\Omega)}^p\notag\\
&=\int_\Omega\mathcal{C}_p
(\nabla u_1+\nabla\varphi,\nabla\varphi)\,dx-\lambda_1\int_\Omega\mathcal{C}_p(u_1+\varphi,\varphi)\,dx.
\label{eq deficit expansion}
\end{align}
We seek a family of the form
\begin{align*}
u_\varepsilon=u_1+\varphi_\varepsilon,
\qquad
\nabla\varphi_\varepsilon=\nabla(u_\varepsilon-u_1),
\end{align*}
for which the gradient remainder attains $c_{\mathrm{deg}}(p)$ and the
scalar remainder is negligible in comparison. Let us fix a level $c$ with
\begin{align*}
0<c<\max_{\overline\Omega}u_1.
\end{align*}
For $0<\varepsilon<\max_{\overline\Omega}u_1-c$, we define the shrinking strip
\begin{align*}
S_\varepsilon:=\{x\in\Omega:c<u_1(x)<c+\varepsilon\}.
\end{align*}
Now we use the nontrivial equality condition from
Lemma~\ref{lem remainder} only on this strip:
\begin{align}\label{eq strip equality condition}
\nabla u_\varepsilon
=\frac{r_0}{1+r_0}\nabla\varphi_\varepsilon
=\frac{r_0}{1+r_0}\nabla(u_\varepsilon-u_1)
\qquad\text{on }S_\varepsilon.
\end{align}
Equivalently, we require
\begin{align*}
\nabla u_\varepsilon=-r_0\nabla u_1
\qquad\text{on }S_\varepsilon.
\end{align*}
Outside the strip, we shall arrange that
\begin{align*}
\nabla\varphi_\varepsilon=0,
\end{align*}
so the other equality condition in Lemma~\ref{lem remainder} holds there.
To construct such $u_\varepsilon$, we set $r_*:=1+r_0$ and define
\begin{align}
T_\varepsilon(s)
&:=\min\{(s-c)_+,\varepsilon\}
=\begin{cases}
0,&s\leq c,\\
s-c,&c<s<c+\varepsilon,\\
\varepsilon,&s\geq c+\varepsilon,
\end{cases}\notag\\
u_\varepsilon&:=u_1-r_*T_\varepsilon(u_1).
\label{eq strip construction}
\end{align}
In particular,
\begin{align*}
u_\varepsilon(x)
=\begin{cases}
u_1(x),&u_1(x)\leq c,\\
r_*c-r_0u_1(x),&c<u_1(x)<c+\varepsilon,\\
u_1(x)-r_*\varepsilon,&u_1(x)\geq c+\varepsilon.
\end{cases}
\end{align*}
These expressions agree at the endpoint levels. Since $T_\varepsilon$
is Lipschitz and $T_\varepsilon(0)=0$, the Sobolev chain rule gives
$T_\varepsilon(u_1)\in W_0^{1,p}(\Omega)$ and hence
$u_\varepsilon\in W_0^{1,p}(\Omega)$. It also gives
\begin{align}\label{eq strip gradients}
\nabla T_\varepsilon(u_1)
&=\mathbf1_{S_\varepsilon}\nabla u_1,\notag\\
\nabla(u_\varepsilon-u_1)
&=-r_*\mathbf1_{S_\varepsilon}\nabla u_1,\notag\\
\nabla u_\varepsilon
&=\begin{cases}
-r_0\nabla u_1,&\text{on }S_\varepsilon,\\
\nabla u_1,&\text{outside }S_\varepsilon
\end{cases}
\end{align}
a.e. in $\Omega$. On the strip, these formulas give
\begin{align*}
\frac{r_0}{1+r_0}\nabla(u_\varepsilon-u_1)
&=\frac{r_0}{1+r_0}\left(-r_*\nabla u_1\right)\\
&=-r_0\nabla u_1\\
&=\nabla u_\varepsilon,
\end{align*}
which verifies the required equality condition \eqref{eq strip equality condition}.
We next estimate the gradient energy carried by $S_\varepsilon$. Splitting the integral over these two regions, we obtain
\begin{align*}
\int_\Omega\mathbf1_{S_\varepsilon}|\nabla u_1|^p\,dx
&=\int_{S_\varepsilon}1\cdot|\nabla u_1|^p\,dx+\int_{\Omega\setminus S_\varepsilon}0\cdot|\nabla u_1|^p\,dx\\
&=\int_{S_\varepsilon}|\nabla u_1|^p\,dx.
\end{align*}
Thus, extending the integration region with this indicator adds only zeros.
Let
\begin{align*}
\theta_\varepsilon
:=\int_\Omega u_1^{p-1}T_\varepsilon(u_1)\,dx.
\end{align*}
Testing \eqref{eq weak eigenfunction} with $T_\varepsilon(u_1)$ and substituting
\eqref{eq strip gradients} yields
\begin{align}\label{eq strip energy}
\int_{S_\varepsilon}|\nabla u_1|^p\,dx
&=\int_\Omega|\nabla u_1|^{p-2}\nabla u_1
\cdot\left(\mathbf1_{S_\varepsilon}\nabla u_1\right)\,dx\notag\\
&=\lambda_1\int_\Omega u_1^{p-1}T_\varepsilon(u_1)\,dx
=\lambda_1\theta_\varepsilon.
\end{align}
Since $\norm{\nabla u_1}_{L^{p}(\Omega)}^p=\lambda_1$, we also have
\begin{align}\label{eq strip complement energy}
\int_{\Omega\setminus S_\varepsilon}|\nabla u_1|^p\,dx
=\lambda_1(1-\theta_\varepsilon).
\end{align}
The bound $0\leq T_\varepsilon\leq\varepsilon$, followed by
H\"older's inequality and $\norm{u_1}_{L^{p}(\Omega)}=1$, gives
\begin{align*}
0\leq\theta_\varepsilon
&\leq\varepsilon\int_\Omega u_1^{p-1}\,dx\\
&\leq\varepsilon\norm{u_1}_{L^{p}(\Omega)}^{p-1}|\Omega|^{1/p}
=\varepsilon|\Omega|^{1/p}.
\end{align*}
Let us choose a fixed level $c'$ with
$c<c'<\max_{\overline\Omega}u_1$. By continuity of $u_1$,
the set $\{u_1>c'\}$ has positive measure. If
$0<\varepsilon<c'-c$, then $T_\varepsilon(u_1)=\varepsilon$ on this set.
Consequently,
\begin{align*}
\theta_\varepsilon
&\geq\int_{\{u_1>c'\}}u_1^{p-1}T_\varepsilon(u_1)\,dx\\
&=\varepsilon\int_{\{u_1>c'\}}u_1^{p-1}\,dx
\geq\varepsilon(c')^{p-1}|\{u_1>c'\}|.
\end{align*}
The upper and lower estimates give
\begin{align}\label{eq strip mass bounds}
0<\varepsilon(c')^{p-1}|\{u_1>c'\}|
\leq\theta_\varepsilon\leq\varepsilon|\Omega|^{1/p}.
\end{align}
In particular, $\theta_\varepsilon\asymp\varepsilon$,
$\theta_\varepsilon\to0$ and
\begin{align*}
0\leq\frac{\varepsilon^2}{\theta_\varepsilon}
\leq\frac{\varepsilon}{(c')^{p-1}|\{u_1>c'\}|}
\longrightarrow0.
\end{align*}
It follows from \eqref{eq strip gradients} and \eqref{eq strip energy} that
\begin{align}\label{eq strip perturbation norm}
\norm{\nabla(u_\varepsilon-u_1)}_{L^{p}(\Omega)}^p
=r_*^p\int_{S_\varepsilon}|\nabla u_1|^p\,dx
=r_*^p\lambda_1\theta_\varepsilon\longrightarrow0.
\end{align}
The Poincar\'e inequality then gives
\begin{align*}
\norm{u_\varepsilon-u_1}_{L^{p}(\Omega)}
\leq\lambda_1^{-1/p}\norm{\nabla(u_\varepsilon-u_1)}_{L^{p}(\Omega)}
\longrightarrow0,
\end{align*}
so $u_\varepsilon\to u_1$ in $W_0^{1,p}(\Omega)$. We now evaluate the two remainders in \eqref{eq deficit expansion}.
On $S_\varepsilon$, \eqref{eq strip gradients} gives
\begin{align*}
\nabla u_\varepsilon
=\frac{r_0}{1+r_0}\nabla(u_\varepsilon-u_1).
\end{align*}
Outside this strip, $\nabla(u_\varepsilon-u_1)=0$.
Thus, equality holds almost everywhere in Lemma~\ref{lem remainder}, and
\eqref{eq strip perturbation norm} gives
\begin{align}\label{eq strip gradient remainder}
&\int_\Omega\mathcal{C}_p
(\nabla u_\varepsilon,\nabla(u_\varepsilon-u_1))\,dx\notag\\
&\qquad=c_{\mathrm{deg}}(p)\norm{\nabla(u_\varepsilon-u_1)}_{L^{p}(\Omega)}^p
=c_{\mathrm{deg}}(p)r_*^p\lambda_1\theta_\varepsilon.
\end{align}
For the scalar remainder, Taylor's formula with integral remainder yields,
for real $s,t$,
\begin{align*}
\mathcal{C}_p(s+t,t)
=p(p-1)t^2\int_0^1(1-\sigma)|s+\sigma t|^{p-2}\,d\sigma.
\end{align*}
This formula is valid at $s=0$ as well since $p>2$ implies that
$s\mapsto|s|^p$ is twice continuously differentiable on $\mathbb R$.
Let us set $s:=u_1(x)$ and $t:=u_\varepsilon(x)-u_1(x)$.
For $0<\varepsilon\leq1$ and $0\leq\sigma\leq1$, the definitions in
\eqref{eq strip construction} and the triangle inequality give
\begin{align*}
|t|\leq r_*\varepsilon,
\qquad |s+\sigma t|\leq\norm{u_1}_{L^{\infty}(\Omega)}+r_*.
\end{align*}
Since $u_1$ is bounded and $\int_0^1(1-\sigma)\,d\sigma=1/2$, it follows that
\begin{align*}
0\leq\mathcal{C}_p(u_\varepsilon,u_\varepsilon-u_1)
\leq\frac{p(p-1)}2
\left(\norm{u_1}_{L^{\infty}(\Omega)}+r_*\right)^{p-2}r_*^2\varepsilon^2.
\end{align*}
Integrating over $\Omega$ and applying \eqref{eq strip mass bounds}, we get
\begin{align}\label{eq strip scalar remainder}
0\leq\int_\Omega\mathcal{C}_p(u_\varepsilon,u_\varepsilon-u_1)\,dx
\leq C\varepsilon^2=o(\theta_\varepsilon),
\end{align}
where $C>0$ depends only on $p$, $\Omega$ and $u_1$ and is independent
of $\varepsilon$.
Substituting \eqref{eq strip gradient remainder} and
\eqref{eq strip scalar remainder} into \eqref{eq deficit expansion}, we obtain
\begin{align*}
c_{\mathrm{deg}}(p)\lambda_1r_*^p\theta_\varepsilon
-\lambda_1C\varepsilon^2
\leq \mathcal{E}(u_\varepsilon)\leq c_{\mathrm{deg}}(p)\lambda_1r_*^p\theta_\varepsilon.
\end{align*}
Dividing by $\lambda_1r_*^p\theta_\varepsilon>0$ gives
\begin{align*}
c_{\mathrm{deg}}(p)-\frac{C\varepsilon^2}{r_*^p\theta_\varepsilon}
\leq\frac{\mathcal{E}(u_\varepsilon)}{\lambda_1r_*^p\theta_\varepsilon}
\leq c_{\mathrm{deg}}(p).
\end{align*}
Since $\varepsilon^2/\theta_\varepsilon\to0$, we conclude that
\begin{align}\label{eq strip deficit limit}
\frac{\mathcal{E}(u_\varepsilon)}{\lambda_1r_*^p\theta_\varepsilon}
\longrightarrow c_{\mathrm{deg}}(p).
\end{align}
It remains to compare the distance to the optimizer line with the size
of the perturbation. By \eqref{eq strip perturbation norm} and
\eqref{eq strip deficit limit}, we have 
\begin{align*}
\frac{\mathcal{E}(u_\varepsilon)}
{\norm{\nabla(u_\varepsilon-u_1)}_{L^{p}(\Omega)}^p}
\longrightarrow c_{\mathrm{deg}}(p).
\end{align*}
The stability quotient, however, uses
\begin{align*}
\mathcal{D}(u_\varepsilon)
=\inf_{a\in\mathbb R}\norm{\nabla(u_\varepsilon-au_1)}_{L^{p}(\Omega)}.
\end{align*}
We therefore need to show that
\begin{align*}
\frac{\mathcal{D}(u_\varepsilon)^p}
{\norm{\nabla(u_\varepsilon-u_1)}_{L^{p}(\Omega)}^p}\longrightarrow1.
\end{align*}
Choosing $a=1$ gives
$\mathcal{D}(u_\varepsilon)\leq\norm{\nabla(u_\varepsilon-u_1)}_{L^{p}(\Omega)}$. To obtain the reverse, it is enough to show that the distance to the optimizer line is asymptotically equal
to the distance to $u_1$. Let us define $a:=1+b$, where $b\in\mathbb R$.
By \eqref{eq strip gradients},
\begin{align*}
\nabla\left(u_\varepsilon-(1+b)u_1\right)
&=\nabla u_\varepsilon-(1+b)\nabla u_1\\
&=\begin{cases}
-(r_*+b)\nabla u_1,&\text{on }S_\varepsilon,\\
-b\nabla u_1,&\text{outside }S_\varepsilon.
\end{cases}
\end{align*}
Taking the $p$th power of the norm and splitting the integral over the
strip and its complement gives
\begin{align}
&\norm{\nabla\left(u_\varepsilon-(1+b)u_1\right)}_{L^{p}(\Omega)}^p\notag\\
&\qquad=|r_*+b|^p\int_{S_\varepsilon}|\nabla u_1|^p\,dx
+|b|^p\int_{\Omega\setminus S_\varepsilon}|\nabla u_1|^p\,dx.
\label{eq strip distance split}
\end{align}
Substituting \eqref{eq strip energy} and
\eqref{eq strip complement energy} into
\eqref{eq strip distance split} and taking the infimum over $b$, we obtain
\begin{align}\label{eq strip distance}
\frac{\mathcal{D}(u_\varepsilon)^p}{\lambda_1}
=\min_{b\in\mathbb R}
\left(\theta_\varepsilon|r_*+b|^p
+(1-\theta_\varepsilon)|b|^p\right).
\end{align}
For sufficiently small $\varepsilon$, \eqref{eq strip mass bounds}
gives $0<\theta_\varepsilon<1$ and $\theta_\varepsilon\to0$.
The minimum in \eqref{eq strip distance} is attained since the
expression is continuous in $b$ and tends to infinity as $|b|\to\infty$. These two terms record the effect of changing the coefficient on the strip
and on its complement. Now let $b_\varepsilon$ be a minimizer. Its value is at most the value at
$b=0$, so
\begin{align*}
\theta_\varepsilon|r_*+b_\varepsilon|^p
+(1-\theta_\varepsilon)|b_\varepsilon|^p
\leq\theta_\varepsilon r_*^p.
\end{align*}
Dropping the first nonnegative term and dividing by
$1-\theta_\varepsilon>0$ yields
\begin{align*}
|b_\varepsilon|^p
\leq\frac{\theta_\varepsilon r_*^p}{1-\theta_\varepsilon}
\longrightarrow0.
\end{align*}
Thus, $b_\varepsilon\to0$. For the lower estimate in \eqref{eq strip distance}, we discard the second
nonnegative term at $b=b_\varepsilon$. For the upper estimate, we compare
again with $b=0$. This gives
\begin{align*}
\theta_\varepsilon|r_*+b_\varepsilon|^p
\leq\frac{\mathcal{D}(u_\varepsilon)^p}{\lambda_1}
\leq\theta_\varepsilon r_*^p.
\end{align*}
Dividing by $r_*^p\theta_\varepsilon>0$, we find
\begin{align*}
\left|1+\frac{b_\varepsilon}{r_*}\right|^p
\leq\frac{\mathcal{D}(u_\varepsilon)^p}
{\lambda_1r_*^p\theta_\varepsilon}\leq1.
\end{align*}
Since $b_\varepsilon\to0$, both tend to $1$.
Recalling \eqref{eq strip perturbation norm}, we conclude that
\begin{align}\label{eq strip distance limit}
\frac{\mathcal{D}(u_\varepsilon)^p}
{\norm{\nabla(u_\varepsilon-u_1)}_{L^{p}(\Omega)}^p}
=\frac{\mathcal{D}(u_\varepsilon)^p}
{\lambda_1r_*^p\theta_\varepsilon}
\longrightarrow1.
\end{align}
We also verify that the distance is positive and tends to zero.
At the minimizer $b_\varepsilon$, \eqref{eq strip distance} gives
\begin{align*}
\frac{\mathcal{D}(u_\varepsilon)^p}{\lambda_1}
=\theta_\varepsilon|r_*+b_\varepsilon|^p
+(1-\theta_\varepsilon)|b_\varepsilon|^p.
\end{align*}
For sufficiently small $\varepsilon$, \eqref{eq strip mass bounds}
ensures that both weights are positive. If $\mathcal{D}(u_\varepsilon)=0$,
both nonnegative terms must vanish, which would imply
\begin{align*}
b_\varepsilon=-r_*,
\qquad b_\varepsilon=0.
\end{align*}
This is impossible since $r_*=1+r_0>0$. Hence
$\mathcal{D}(u_\varepsilon)>0$.
We choose $a=1$ in the definition of the distance and apply
\eqref{eq strip perturbation norm} and \eqref{eq strip mass bounds} to obtain
\begin{align*}
0\leq\mathcal{D}(u_\varepsilon)^p
&\leq\norm{\nabla(u_\varepsilon-u_1)}_{L^{p}(\Omega)}^p\\
&=r_*^p\lambda_1\theta_\varepsilon\longrightarrow0.
\end{align*}
Consequently,
\begin{align}\label{eq strip distance admissibility}
0<\mathcal{D}(u_\varepsilon)\longrightarrow0.
\end{align}
The limits \eqref{eq strip deficit limit} and \eqref{eq strip distance limit}
imply
\begin{align}\label{eq strip quotient limit}
\mathcal Q_p(u_\varepsilon)
=\frac{\mathcal{E}(u_\varepsilon)/(\lambda_1r_*^p\theta_\varepsilon)}
{\mathcal{D}(u_\varepsilon)^p/(\lambda_1r_*^p\theta_\varepsilon)}
\longrightarrow c_{\mathrm{deg}}(p).
\end{align}
We finally normalize the family to apply the definition of
$c_{\mathrm{loc}}(p)$. By \eqref{eq strip perturbation norm} and the reverse
triangle inequality,
\begin{align*}
\left|\norm{\nabla u_\varepsilon}_{L^{p}(\Omega)}-\norm{\nabla u_1}_{L^{p}(\Omega)}\right|
\leq\norm{\nabla(u_\varepsilon-u_1)}_{L^{p}(\Omega)}\longrightarrow0.
\end{align*}
Since $\norm{\nabla u_1}_{L^{p}(\Omega)}^p=\lambda_1$, it follows that
\begin{align}\label{eq strip normalization factor}
\norm{\nabla u_\varepsilon}_{L^{p}(\Omega)}\longrightarrow\lambda_1^{1/p}>0.
\end{align}
Thus, the normalizing factor is nonzero for small $\varepsilon$ and
\begin{align*}
\norm{\nabla\left(\frac{u_\varepsilon}
{\norm{\nabla u_\varepsilon}_{L^{p}(\Omega)}}\right)}_{L^{p}(\Omega)}
=\frac{\norm{\nabla u_\varepsilon}_{L^{p}(\Omega)}}
{\norm{\nabla u_\varepsilon}_{L^{p}(\Omega)}}=1.
\end{align*}
Since $u_\varepsilon\to u_1$ in $W_0^{1,p}(\Omega)$, the convergence
in \eqref{eq strip normalization factor} also implies
\begin{align*}
\frac{u_\varepsilon}{\norm{\nabla u_\varepsilon}_{L^{p}(\Omega)}}
\longrightarrow\frac{u_1}{\lambda_1^{1/p}}
\quad\text{in }W_0^{1,p}(\Omega).
\end{align*}
For $t>0$, the distance is homogeneous of degree one. Indeed,
\begin{align*}
\mathcal{D}(tu)
&=\inf_{a\in\mathbb R}\norm{\nabla(tu-au_1)}_{L^{p}(\Omega)}\\
&=t\inf_{a\in\mathbb R}
\norm{\nabla\left(u-\frac at u_1\right)}_{L^{p}(\Omega)}
=t\mathcal{D}(u),
\end{align*}
since $a/t$ ranges over all of $\mathbb R$.
By \eqref{eq strip distance admissibility} and homogeneity, the normalized
family has positive distance
\begin{align*}
\mathcal{D}\left(\frac{u_\varepsilon}{\norm{\nabla u_\varepsilon}_{L^{p}(\Omega)}}\right)
=\frac{\mathcal{D}(u_\varepsilon)}{\norm{\nabla u_\varepsilon}_{L^{p}(\Omega)}}>0.
\end{align*}
Choosing $a=1$ in the definition of $\mathcal{D}(u_\varepsilon)$ further
gives
\begin{align*}
0<\mathcal{D}\left(\frac{u_\varepsilon}
{\norm{\nabla u_\varepsilon}_{L^{p}(\Omega)}}\right)
&\leq\frac{\norm{\nabla(u_\varepsilon-u_1)}_{L^{p}(\Omega)}}
{\norm{\nabla u_\varepsilon}_{L^{p}(\Omega)}}\\
&\longrightarrow0,
\end{align*}
by \eqref{eq strip perturbation norm} and
\eqref{eq strip normalization factor}. The deficit is homogeneous of degree $p$:
\begin{align*}
\mathcal{E}(tu)
=\norm{\nabla(tu)}_{L^{p}(\Omega)}^p-\lambda_1\norm{tu}_{L^{p}(\Omega)}^p
=t^p\mathcal{E}(u).
\end{align*}
Since $\mathcal{D}(tu)^p=t^p\mathcal{D}(u)^p$, the quotient is homogeneous
of degree zero whenever $\mathcal{D}(u)>0$:
\begin{align*}
\mathcal Q_p(tu)
=\frac{t^p\mathcal{E}(u)}{t^p\mathcal{D}(u)^p}
=\mathcal Q_p(u).
\end{align*}
In particular, \eqref{eq strip quotient limit} yields
\begin{align*}
\mathcal Q_p\left(\frac{u_\varepsilon}
{\norm{\nabla u_\varepsilon}_{L^{p}(\Omega)}}\right)
=\mathcal Q_p(u_\varepsilon)\longrightarrow c_{\mathrm{deg}}(p).
\end{align*}
Recall that
\begin{align*}
c_{\mathrm{loc}}(p)
=\lim_{\delta\to 0^+}\inf_{\substack{u\in W_0^{1,p}(\Omega)\\
\norm{\nabla u}_{L^{p}(\Omega)}=1,\ 0<\mathcal{D}(u)<\delta}}
\mathcal Q_p(u).
\end{align*}
Fixing $\delta>0$, for all sufficiently small $\varepsilon$, the normalized
functions belong to the set in this infimum. Its infimum is therefore
at most the quotient of each such function. Passing to the limit in
$\varepsilon$, we obtain
\begin{align*}
\inf_{\substack{u\in W_0^{1,p}(\Omega)\\
\norm{\nabla u}_{L^{p}(\Omega)}=1,\ 0<\mathcal{D}(u)<\delta}}
\mathcal Q_p(u)
\leq c_{\mathrm{deg}}(p).
\end{align*}
This holds for every $\delta>0$. Letting $\delta\to 0^+$ proves
\begin{align}\label{eq local upper bound}
c_{\mathrm{loc}}(p)\leq c_{\mathrm{deg}}(p).
\end{align}

\noindent\textbf{(ii) Lower bound.} We first establish an estimate for orthogonal perturbations. Let
$\varphi_j\in W_0^{1,p}(\Omega)\setminus\{0\}$ satisfy
$\varphi_j\to0$ in $W_0^{1,p}(\Omega)$ and
$\int_\Omega u_1^{p-1}\varphi_j\,dx=0$ for every $j$. We claim that
\begin{align}\label{eq transverse lower bound}
\liminf_{j\to\infty}
\frac{\mathcal{E}(u_1+\varphi_j)}
{\norm{\nabla\varphi_j}_{L^{p}(\Omega)}^p}
\geq c_{\mathrm{deg}}(p).
\end{align}
To prove this, let us set
\begin{align}\label{eq lower perturbation scales}
t_j:=\norm{\nabla\varphi_j}_{L^{p}(\Omega)},
\qquad
m_j^2:=\int_\Omega u_1^{p-2}\varphi_j^2\,dx.
\end{align}
The assumptions on the perturbations and positivity of $u_1$ give
\begin{align}\label{eq lower scale properties}
t_j\longrightarrow0,
\qquad t_j>0,
\qquad m_j>0.
\end{align}
Suppose that \eqref{eq transverse lower bound}
fails. After passing to a subsequence, there is a fixed $\delta>0$
such that
\begin{align}\label{eq lower contradiction assumption}
\mathcal{E}(u_1+\varphi_j)
\leq\left(c_{\mathrm{deg}}(p)-\delta\right)t_j^p
\qquad\text{for every }j.
\end{align}

\noindent\textit{The main estimate.}
We fix $\vartheta\in(0,1)$, choose $\tau$ from Lemma~\ref{lem taylor},
and define
\begin{align*}
S_j(\tau):=\{x\in\Omega:
|\nabla\varphi_j(x)|\leq\tau|\nabla u_1(x)|\}.
\end{align*}
For the gradient remainder, Lemma~\ref{lem remainder} gives
\begin{align*}
&\mathcal{C}_p(\nabla u_1+\nabla\varphi_j,\nabla\varphi_j)
-c_{\mathrm{deg}}(p)|\nabla\varphi_j|^p\geq0
\end{align*}
a.e. in $\Omega$.
On $S_j(\tau)$, we have
\begin{align*}
|\nabla\varphi_j|\leq\tau|\nabla u_1|.
\end{align*}
We may therefore apply \eqref{eq taylor vector lower} with
$\xi:=\nabla u_1$ and $\eta:=\nabla\varphi_j$:
\begin{align*}
&\mathcal{C}_p(\nabla u_1+\nabla\varphi_j,\nabla\varphi_j)
-c_{\mathrm{deg}}(p)|\nabla\varphi_j|^p\geq\frac{p(1-\vartheta)}2
\langle\mathcal{A}(\nabla u_1)\nabla\varphi_j,\nabla\varphi_j\rangle
\end{align*}
a.e. on $S_j(\tau)$. We split the integral over $S_j(\tau)$ and its complement. The contribution
from the complement is nonnegative by Lemma~\ref{lem remainder}, so we may
drop it in a lower estimate. By \eqref{eq lower perturbation scales},
\begin{align}
&\int_\Omega\mathcal{C}_p
(\nabla u_1+\nabla\varphi_j,\nabla\varphi_j)\,dx
-c_{\mathrm{deg}}(p)\norm{\nabla\varphi_j}_{L^{p}(\Omega)}^p\notag\\
&\quad=\int_{S_j(\tau)}\left[
\mathcal{C}_p(\nabla u_1+\nabla\varphi_j,\nabla\varphi_j)
-c_{\mathrm{deg}}(p)|\nabla\varphi_j|^p\right]dx\notag\\
&\qquad+\int_{\Omega\setminus S_j(\tau)}\left[
\mathcal{C}_p(\nabla u_1+\nabla\varphi_j,\nabla\varphi_j)
-c_{\mathrm{deg}}(p)|\nabla\varphi_j|^p\right]dx\notag\\
&\quad\geq\int_{S_j(\tau)}\left[
\mathcal{C}_p(\nabla u_1+\nabla\varphi_j,\nabla\varphi_j)
-c_{\mathrm{deg}}(p)|\nabla\varphi_j|^p\right]dx\notag\\
&\quad\geq\frac{p(1-\vartheta)}2\int_{S_j(\tau)}
\langle\mathcal{A}(\nabla u_1)\nabla\varphi_j,\nabla\varphi_j\rangle\,dx.
\label{eq lower gradient remainder}
\end{align}
For the scalar remainder, we apply \eqref{eq taylor scalar upper} with
$\xi:=u_1(x)>0$ and $\eta:=\varphi_j(x)$. This gives
\begin{align*}
\mathcal{C}_p(u_1+\varphi_j,\varphi_j)
\leq\frac{(1+\vartheta)p(p-1)}2u_1^{p-2}\varphi_j^2
+c_\vartheta|\varphi_j|^p
\end{align*}
a.e. in $\Omega$.
We integrate over $\Omega$ and recall \eqref{eq lower perturbation scales}
to obtain
\begin{align}
\int_\Omega\mathcal{C}_p(u_1+\varphi_j,\varphi_j)\,dx &\leq\frac{(1+\vartheta)p(p-1)}2
\int_\Omega u_1^{p-2}\varphi_j^2\,dx
+c_\vartheta\int_\Omega|\varphi_j|^p\,dx\notag\\
&=\frac{(1+\vartheta)p(p-1)}2m_j^2
+c_\vartheta\norm{\varphi_j}_{L^{p}(\Omega)}^p.
\label{eq lower scalar remainder}
\end{align}
We substitute \eqref{eq lower gradient remainder} and
\eqref{eq lower scalar remainder} into \eqref{eq deficit expansion} and
compare with \eqref{eq lower contradiction assumption}. It then follows that
\begin{align}
\frac{p(1-\vartheta)}2\int_{S_j(\tau)}
\langle\mathcal{A}(\nabla u_1)\nabla\varphi_j,\nabla\varphi_j\rangle\,dx
+\delta t_j^p\leq\frac{(1+\vartheta)p(p-1)}2\lambda_1m_j^2
+c_\vartheta\lambda_1\norm{\varphi_j}_{L^{p}(\Omega)}^p.
\label{eq basic inequality}
\end{align}
Notice that after dividing \eqref{eq basic inequality} by $m_j^2$, dropping the nonnegative term $\delta t_j^p/m_j^2$ and multiplying by $2/p$, we get
\begin{align*}
&(1-\vartheta)\int_{S_j(\tau)}
\langle\mathcal{A}(\nabla u_1)\nabla v_j,\nabla v_j\rangle\,dx\leq(1+\vartheta)(p-1)\lambda_1
+\frac{2c_\vartheta\lambda_1}{p}
\frac{\norm{\varphi_j}_{L^p(\Omega)}^p}{m_j^2},
\end{align*}
where $v_j:=\varphi_j/m_j$. We will prove below that
\begin{align*}
\norm{\varphi_j}_{L^p(\Omega)}^p=o(m_j^2),
\qquad t_j^p=O(m_j^2).
\end{align*}
They will ensure that the last term tends to zero and that $v_j$ is
bounded in $\mathcal{H}_{u_1}$. Compactness will then give a subsequence with
\begin{align*}
v_j\rightharpoonup v\quad\text{in }\mathcal{H}_{u_1},
\qquad v_j\longrightarrow v\quad\text{in }L^2(\Omega),
\end{align*}
and we will show that normalization and orthogonality pass to the limit:
\begin{align*}
\int_\Omega u_1^{p-2}v^2\,dx=1,
\qquad \int_\Omega u_1^{p-1}v\,dx=0.
\end{align*}
After justifying passage to the limit on the varying sets $S_j(\tau)$,
we will obtain, for every fixed $\vartheta\in(0,1)$,
\begin{align*}
(1-\vartheta)\int_\Omega
\langle\mathcal{A}(\nabla u_1)\nabla v,\nabla v\rangle\,dx
\leq(1+\vartheta)(p-1)\lambda_1.
\end{align*}
Letting $\vartheta\to 0^+$ will give the upper bound
\begin{align*}
\int_\Omega
\langle\mathcal{A}(\nabla u_1)\nabla v,\nabla v\rangle\,dx
\leq(p-1)\lambda_1.
\end{align*}
On the other hand, \eqref{eq weighted spectral inequality} and the
normalization of $v$ will give
\begin{align*}
\int_\Omega
\langle\mathcal{A}(\nabla u_1)\nabla v,\nabla v\rangle\,dx
&\geq(p-1)\lambda_1\int_\Omega u_1^{p-2}v^2\,dx\\
&=(p-1)\lambda_1.
\end{align*}
Thus, equality will hold, forcing $v=a u_1$ for some $a\in\mathbb R$.
Since $\int_\Omega u_1^p\,dx=1$, the two limit identities will become
\begin{align*}
0=\int_\Omega u_1^{p-1}v\,dx=a,
\qquad
1=\int_\Omega u_1^{p-2}v^2\,dx=a^2,
\end{align*}
which is impossible. This will prove \eqref{eq transverse lower bound}. Finally, we will remove the component
along $u_1$ from an arbitrary normalized sequence approaching
$\mathbb R u_1$ and apply this bound to obtain
$c_{\mathrm{loc}}(p)\geq c_{\mathrm{deg}}(p)$.
Together with \eqref{eq local upper bound}, this will prove the desired
equality. We now justify these steps.

\noindent\textit{Comparison of the two scales.}
We claim that
\begin{align}\label{eq size comparison}
\norm{\varphi_j}_{L^{p}(\Omega)}^p=o(m_j^2),
\qquad t_j^p=O(m_j^2).
\end{align}
The second estimate will control the weighted gradient energy of
$v_j$ on $\Omega\setminus S_j(\tau)$, while
\eqref{eq basic inequality} will control it on $S_j(\tau)$.

The normalized perturbations satisfy
\begin{align*}
\norm{\nabla(\varphi_j/t_j)}_{L^{p}(\Omega)}=1.
\end{align*}
By the Poincar\'e inequality, we also have
\begin{align*}
\norm{\varphi_j/t_j}_{L^{p}(\Omega)}
\leq\lambda_1^{-1/p}
\norm{\nabla(\varphi_j/t_j)}_{L^{p}(\Omega)}
=\lambda_1^{-1/p}.
\end{align*}
Thus, the sequence is bounded in $W_0^{1,p}(\Omega)$. We now apply Rellich
compactness and pass to a subsequence such that
\begin{align}\label{eq normalized perturbations Lp convergence}
\frac{\varphi_j}{t_j}\longrightarrow\psi
\quad\text{in }L^p(\Omega).
\end{align}
Since $p>2$ and $|\Omega|<\infty$, H\"older's inequality and
\eqref{eq normalized perturbations Lp convergence} give
\begin{align}\label{eq normalized perturbations L2 convergence}
\norm{\frac{\varphi_j}{t_j}-\psi}_{L^{2}(\Omega)}
\leq |\Omega|^{\frac12-\frac1p}
\norm{\frac{\varphi_j}{t_j}-\psi}_{L^{p}(\Omega)}
\longrightarrow0.
\end{align}
Hence, the same subsequence converges to $\psi$ in both spaces.
By \eqref{eq normalized perturbations L2 convergence} and boundedness
of $u_1$, we obtain
\begin{align*}
\frac{m_j^2}{t_j^2}
=\int_\Omega u_1^{p-2}\left(\frac{\varphi_j}{t_j}\right)^2\,dx
\longrightarrow
\int_\Omega u_1^{p-2}\psi^2\,dx.
\end{align*}
If the limit is nonzero, positivity of the weight gives
\begin{align*}
\psi\neq0
\quad\Longrightarrow\quad
\int_\Omega u_1^{p-2}\psi^2\,dx>0.
\end{align*}
Since $p>2$ and $t_j\to0$ by \eqref{eq lower scale properties}, we obtain
\begin{align*}
\frac{t_j^p}{m_j^2}
&=\frac{t_j^{p-2}}{m_j^2/t_j^2}\longrightarrow0,\\
\frac{\norm{\varphi_j}_{L^{p}(\Omega)}^p}{m_j^2}
&=\norm{\varphi_j/t_j}_{L^{p}(\Omega)}^p\frac{t_j^p}{m_j^2}
\longrightarrow0.
\end{align*}
Thus, when $\psi\neq0$, we have proved
\begin{align*}
t_j^p=o(m_j^2),
\qquad \norm{\varphi_j}_{L^{p}(\Omega)}^p=o(m_j^2),
\end{align*}
so both assertions in \eqref{eq size comparison} hold in this case.
If the weighted limit is zero, positivity of the weight forces $\psi=0$.
By \eqref{eq normalized perturbations Lp convergence}, we then have
\begin{align}\label{eq lower zero limit ratio}
\psi=0
\quad\Longrightarrow\quad
\frac{\norm{\varphi_j}_{L^{p}(\Omega)}^p}{t_j^p}
=\norm{\varphi_j/t_j}_{L^{p}(\Omega)}^p\longrightarrow0.
\end{align}
In this remaining case, \eqref{eq lower zero limit ratio} gives smallness
relative to $t_j^p$. To conclude \eqref{eq size comparison}, we still need
\begin{align*}
t_j^p=O(m_j^2).
\end{align*}
This bound will also imply that
$\norm{\varphi_j}_{L^{p}(\Omega)}^p=o(m_j^2)$ by
\eqref{eq lower zero limit ratio}. We now derive the bound from
\eqref{eq basic inequality}.
We take $\vartheta=1/2$ in \eqref{eq basic inequality} and drop
the nonnegative integral to obtain
\begin{align}\label{eq lower half parameter estimate}
\delta t_j^p\leq\frac{3p(p-1)}{4}\lambda_1m_j^2
+c_{1/2}\lambda_1\norm{\varphi_j}_{L^{p}(\Omega)}^p.
\end{align}
Since $c_{1/2}$, $\lambda_1$, and $\delta>0$ are fixed,
\eqref{eq lower zero limit ratio} allows us to choose $j$ sufficiently
large that
\begin{align*}
\frac{\norm{\varphi_j}_{L^{p}(\Omega)}^p}{t_j^p}
\leq\frac{\delta}{2c_{1/2}\lambda_1}.
\end{align*}
We multiply by $c_{1/2}\lambda_1t_j^p>0$, which is permitted by
\eqref{eq lower scale properties}, to get
\begin{align}\label{eq lower scalar error absorption}
c_{1/2}\lambda_1\norm{\varphi_j}_{L^{p}(\Omega)}^p
\leq\frac{\delta}{2}t_j^p.
\end{align}
Then, substitute \eqref{eq lower scalar error absorption} into
\eqref{eq lower half parameter estimate}:
\begin{align*}
\delta t_j^p
\leq\frac{3p(p-1)}4\lambda_1m_j^2+\frac{\delta}{2}t_j^p.
\end{align*}
Subtracting $\delta t_j^p/2$ from both sides and dividing by $m_j^2>0$, we obtain
\begin{align}
\frac{t_j^p}{m_j^2}
\leq\frac{3p(p-1)\lambda_1}{2\delta}.
\label{eq lower bounded scale ratio}
\end{align}
Thus, \eqref{eq lower bounded scale ratio} proves $t_j^p=O(m_j^2)$
in this case. Together with \eqref{eq lower zero limit ratio}, it also gives
\begin{align*}
\frac{\norm{\varphi_j}_{L^{p}(\Omega)}^p}{m_j^2}
&=\frac{\norm{\varphi_j}_{L^{p}(\Omega)}^p}{t_j^p}
\frac{t_j^p}{m_j^2}\longrightarrow0.
\end{align*}
This proves \eqref{eq size comparison} in both cases.

\noindent\textit{A nonzero weighted limit.} Let us normalize by the weighted scalar norm:
\begin{align*}
v_j:=\frac{\varphi_j}{m_j},
\qquad \int_\Omega u_1^{p-2}v_j^2\,dx=1.
\end{align*}
We fix $\vartheta=1/2$ and its associated $\tau$. Since $m_j>0$ by
\eqref{eq lower scale properties}, we may divide \eqref{eq basic inequality}
by $m_j^2$. The normalization gives
\begin{align*}
\nabla v_j=\frac{\nabla\varphi_j}{m_j},
\end{align*}
so we obtain
\begin{align}
&\frac p4\int_{S_j(\tau)}
\langle\mathcal{A}(\nabla u_1)\nabla v_j,\nabla v_j\rangle\,dx
+\delta\frac{t_j^p}{m_j^2}\leq\frac{3p(p-1)}4\lambda_1
+c_{1/2}\lambda_1
\frac{\norm{\varphi_j}_{L^{p}(\Omega)}^p}{m_j^2}.
\label{eq weighted normalized basic estimate}
\end{align}
The bound \eqref{eq taylor quadratic lower}, with $\xi:=\nabla u_1$
and $\eta:=\nabla v_j$, gives
\begin{align*}
\langle\mathcal{A}(\nabla u_1)\nabla v_j,\nabla v_j\rangle
\geq|\nabla u_1|^{p-2}|\nabla v_j|^2.
\end{align*}
We drop the nonnegative term $\delta t_j^p/m_j^2$ from
\eqref{eq weighted normalized basic estimate}, apply this lower bound,
and multiply by $4/p$ to obtain
\begin{align}\label{eq weighted restricted preliminary estimate}
&\int_{S_j(\tau)}|\nabla u_1|^{p-2}|\nabla v_j|^2\,dx\leq3(p-1)\lambda_1
+\frac{4c_{1/2}\lambda_1}{p}
\frac{\norm{\varphi_j}_{L^{p}(\Omega)}^p}{m_j^2}.
\end{align}
By the Poincar\'e inequality and \eqref{eq size comparison},
\begin{align*}
3(p-1)\lambda_1
+\frac{4c_{1/2}\lambda_1}{p}
\frac{\norm{\varphi_j}_{L^{p}(\Omega)}^p}{m_j^2}
&\leq 3(p-1)\lambda_1
+\frac{4c_{1/2}}{p}\frac{t_j^p}{m_j^2}
\leq C
\end{align*}
for all sufficiently large $j$, where $C>0$ is independent of $j$.
Together with \eqref{eq weighted restricted preliminary estimate}, this gives,
for all sufficiently large $j$,
\begin{align}\label{eq weighted restricted gradient bound}
\int_{S_j(\tau)}|\nabla u_1|^{p-2}|\nabla v_j|^2\,dx\leq C.
\end{align}
On the complement, we have the pointwise implication
\begin{align*}
|\nabla\varphi_j|>\tau|\nabla u_1|
\quad\Longrightarrow\quad
|\nabla u_1|^{p-2}|\nabla\varphi_j|^2
\leq\tau^{2-p}|\nabla\varphi_j|^p.
\end{align*}
Hence,
\begin{align*}
\int_{\Omega\setminus S_j(\tau)}
|\nabla u_1|^{p-2}|\nabla v_j|^2\,dx
&\leq\frac{\tau^{2-p}}{m_j^2}
\int_{\Omega\setminus S_j(\tau)}|\nabla\varphi_j|^p\,dx\\
&\leq\tau^{2-p}\frac{t_j^p}{m_j^2}\leq C.
\end{align*}
We add the estimate on the complement to
\eqref{eq weighted restricted gradient bound} and obtain
\begin{align}\label{eq weighted full gradient bound}
\norm{v_j}_{\mathcal{H}_{u_1}}^2
=\int_\Omega |\nabla u_1|^{p-2}|\nabla v_j|^2\,dx\leq C.
\end{align}
The compact embedding yields a subsequence such that
\begin{align*}
v_j\rightharpoonup v\quad\text{in }\mathcal{H}_{u_1},
\qquad v_j\longrightarrow v\quad\text{in }L^2(\Omega).
\end{align*}
To pass the normalization to the limit, we use boundedness of $u_1$
and the Cauchy-Schwarz inequality:
\begin{align*}
\left|\int_\Omega u_1^{p-2}(v_j^2-v^2)\,dx\right|
&\leq\norm{u_1}_{L^\infty(\Omega)}^{p-2}
\int_\Omega|v_j-v||v_j+v|\,dx\\
&\leq\norm{u_1}_{L^\infty(\Omega)}^{p-2}
\norm{v_j-v}_{L^2(\Omega)}
\left(\norm{v_j}_{L^2(\Omega)}+\norm{v}_{L^2(\Omega)}\right)
\longrightarrow0.
\end{align*}
Strong convergence in $L^2(\Omega)$ implies that
$\norm{v_j-v}_{L^2(\Omega)}\to0$ and that
$\norm{v_j}_{L^2(\Omega)}$ is bounded.
Likewise, since $u_1$ is bounded and $|\Omega|<\infty$, we have
$u_1^{p-1}\in L^2(\Omega)$, and hence
\begin{align*}
\left|\int_\Omega u_1^{p-1}(v_j-v)\,dx\right|
\leq\norm{u_1^{p-1}}_{L^2(\Omega)}
\norm{v_j-v}_{L^2(\Omega)}\longrightarrow0.
\end{align*}
Recalling $v_j=\varphi_j/m_j$, normalization, and orthogonality,
these estimates give
\begin{align}\label{eq limit normalization}
\int_\Omega u_1^{p-2}v^2\,dx
&=\lim_{j\to\infty}\frac{1}{m_j^2}
\int_\Omega u_1^{p-2}\varphi_j^2\,dx=1,
\notag\\
\int_\Omega u_1^{p-1}v\,dx
&=\lim_{j\to\infty}\frac{1}{m_j}
\int_\Omega u_1^{p-1}\varphi_j\,dx=0.
\end{align}

\noindent\textit{Passing to the limit on the varying sets.}
The only remaining point is that the integrals in
\eqref{eq basic inequality} are over $S_j(\tau)$ rather than all
of $\Omega$. Let us introduce the weighted gradients
\begin{align*}
Z_j:=|\nabla u_1|^{(p-2)/2}\nabla v_j.
\end{align*}
By \eqref{eq weighted full gradient bound},
\begin{align*}
\norm{Z_j}_{L^2(\Omega)}^2
&=\int_\Omega
\left||\nabla u_1|^{(p-2)/2}\nabla v_j\right|^2\,dx\\
&=\int_\Omega|\nabla u_1|^{p-2}|\nabla v_j|^2\,dx
=\norm{v_j}_{\mathcal{H}_{u_1}}^2\leq C^2.
\end{align*}
Hence $\norm{Z_j}_{L^2(\Omega)}\leq C$, with $C$ independent of $j$.
Moreover,
\begin{align*}
Z_j\rightharpoonup Z\quad\text{in }L^2(\Omega;\mathbb R^n),
\end{align*}
where $Z$ is the weighted gradient of $v$, defined by continuous
extension from $W_0^{1,p}(\Omega)$. After a further subsequence,
\begin{align*}
\nabla\varphi_j\longrightarrow0\quad\text{a.e. in }\Omega.
\end{align*}
Consequently, for every fixed $\tau>0$,
\begin{align*}
\mathbf{1}_{S_j(\tau)}\longrightarrow1
\quad\text{a.e. on }\{\nabla u_1\neq0\}.
\end{align*}
On the zero set of the weight,
\begin{align*}
Z_j=0\quad\text{a.e. on }\{\nabla u_1=0\}.
\end{align*}
Fix $Y\in L^2(\Omega;\mathbb R^n)$. Since $Z_j$ vanishes on
$\{\nabla u_1=0\}$, the Cauchy-Schwarz inequality gives
\begin{align*}
\left|\int_{\Omega\setminus S_j(\tau)}Z_j\cdot Y\,dx\right|
&=\left|\int_{\{\nabla u_1\neq0\}\setminus S_j(\tau)}
Z_j\cdot Y\,dx\right|\\
&\leq\norm{Z_j}_{L^{2}(\Omega)}
\left(\int_{\{\nabla u_1\neq0\}\setminus S_j(\tau)}|Y|^2\,dx\right)^{1/2}
\\
&\leq C\left(\int_\Omega
\mathbf{1}_{\{\nabla u_1\neq0\}\setminus S_j(\tau)}|Y|^2\,dx\right)^{1/2}.
\end{align*}
The integrand in the last line equals
\begin{align*}
\begin{cases}
|Y(x)|^2,&\text{if }\nabla u_1(x)\neq0\text{ and }
|\nabla\varphi_j(x)|>\tau|\nabla u_1(x)|,\\
0,&\text{otherwise}.
\end{cases}
\end{align*}
Fix a point $x$ where $\nabla\varphi_j(x)\to0$ and $Y(x)$ is finite.
If $\nabla u_1(x)=0$, the first condition fails, so the expression is
always zero. If $\nabla u_1(x)\neq0$, the threshold
$\tau|\nabla u_1(x)|$ is a fixed positive number, while
$|\nabla\varphi_j(x)|\to0$. Eventually the gradient falls below this
threshold, so the second condition fails as well. Since this applies
at almost every point, we obtain
\begin{align*}
\mathbf{1}_{\{\nabla u_1\neq0\}\setminus S_j(\tau)}|Y|^2
&\longrightarrow0\quad\text{a.e. in }\Omega,\\
0\leq\mathbf{1}_{\{\nabla u_1\neq0\}\setminus S_j(\tau)}|Y|^2
&\leq |Y|^2\in L^1(\Omega).
\end{align*}
Thus, the last integral tends to zero by dominated convergence, and hence
\begin{align}\label{eq weighted gradient complement limit}
\int_{\Omega\setminus S_j(\tau)}Z_j\cdot Y\,dx\longrightarrow0.
\end{align}
For every fixed $Y\in L^2(\Omega;\mathbb R^n)$, we can therefore write
\begin{align*}
\int_\Omega\mathbf{1}_{S_j(\tau)}Z_j\cdot Y\,dx
&=\int_\Omega Z_j\cdot Y\,dx
-\int_{\Omega\setminus S_j(\tau)}Z_j\cdot Y\,dx\\
&\longrightarrow\int_\Omega Z\cdot Y\,dx,
\end{align*}
where the first term converges by $Z_j\rightharpoonup Z$ and the second
term tends to zero by \eqref{eq weighted gradient complement limit}.
Since this holds for every such $Y$, the definition of weak convergence gives
\begin{align*}
\mathbf{1}_{S_j(\tau)}Z_j\rightharpoonup Z
\quad\text{in }L^2(\Omega;\mathbb R^n).
\end{align*}
Now let us define the direction field
\begin{align*}
\nu(x):=\begin{cases}
\dfrac{\nabla u_1(x)}{|\nabla u_1(x)|},&\nabla u_1(x)\neq0,\\
0,&\nabla u_1(x)=0.
\end{cases}
\end{align*}
By the definition \eqref{eq linearized matrix definition}, on
$\{\nabla u_1\neq0\}$ we have
\begin{align*}
\mathcal{A}(\nabla u_1)
=|\nabla u_1|^{p-2}\bigl(I+(p-2)\nu\otimes\nu\bigr).
\end{align*}
The tensor product acts by
\begin{align*}
(\nu\otimes\nu)\nabla v_j
&=\nu(\nu\cdot\nabla v_j),\\
\langle(\nu\otimes\nu)\nabla v_j,\nabla v_j\rangle
&=(\nu\cdot\nabla v_j)^2.
\end{align*}
Expanding the quadratic form and recalling the definition of $Z_j$, we obtain
\begin{align}\label{eq weighted quadratic form identity}
&\langle\mathcal{A}(\nabla u_1)\nabla v_j,\nabla v_j\rangle\notag\\
&\qquad=|\nabla u_1|^{p-2}
\left(|\nabla v_j|^2+(p-2)|\nu\cdot\nabla v_j|^2\right)\notag\\
&\qquad=|Z_j|^2+(p-2)|\nu\cdot Z_j|^2.
\end{align}
On $\{\nabla u_1=0\}$, both sides vanish because
$\mathcal{A}(0)=0$ and $p>2$, so the identity holds almost everywhere
in $\Omega$. By \eqref{eq weighted quadratic form identity} and weak lower
semicontinuity, we obtain
\begin{align}\label{eq varying sets quadratic lower bound}
&\liminf_{j\to\infty}\int_{S_j(\tau)}
\langle\mathcal{A}(\nabla u_1)\nabla v_j,\nabla v_j\rangle\,dx\notag\\
&\qquad=\liminf_{j\to\infty}\left(
\norm{\mathbf{1}_{S_j(\tau)}Z_j}_{L^{2}(\Omega)}^2
\right.\notag\\
&\qquad\qquad\left.
+(p-2)\norm{\nu\cdot\mathbf{1}_{S_j(\tau)}Z_j}_{L^{2}(\Omega)}^2\right)\notag\\
&\qquad\geq\norm{Z}_{L^{2}(\Omega)}^2+(p-2)\norm{\nu\cdot Z}_{L^{2}(\Omega)}^2\notag\\
&\qquad=\int_\Omega\langle\mathcal{A}(\nabla u_1)\nabla v,\nabla v\rangle\,dx.
\end{align}
This holds for every fixed $\tau>0$ on the same subsequence.

\noindent\textit{The contradiction.}
Let us return to \eqref{eq basic inequality} with arbitrary
$\vartheta\in(0,1)$ and its corresponding $\tau$. Dividing by $m_j^2$,
dropping $\delta t_j^p/m_j^2\geq0$ and passing to the limit, by
\eqref{eq size comparison} and \eqref{eq varying sets quadratic lower bound}, we get
\begin{align*}
(1-\vartheta)\int_\Omega
\langle\mathcal{A}(\nabla u_1)\nabla v,\nabla v\rangle\,dx
\leq(1+\vartheta)(p-1)\lambda_1.
\end{align*}
Letting $\vartheta\to 0^+$, we find from
\eqref{eq weighted spectral inequality} and
\eqref{eq limit normalization} that
\begin{align*}
(p-1)\lambda_1
&\leq\int_\Omega\langle\mathcal{A}(\nabla u_1)\nabla v,\nabla v\rangle\,dx
\leq(p-1)\lambda_1.
\end{align*}
Thus equality holds in \eqref{eq weighted spectral inequality}, and
its equality characterization gives
\begin{align*}
v=a u_1\qquad\text{for some }a\in\mathbb R.
\end{align*}
But
\begin{align*}
0=\int_\Omega u_1^{p-1}v\,dx=a\int_\Omega u_1^p\,dx=a,
\qquad
1=\int_\Omega u_1^{p-2}v^2\,dx=a^2,
\end{align*}
which is impossible. This proves \eqref{eq transverse lower bound}.

\smallskip
\noindent\textit{Lower bound for the local constant.}
Consider an arbitrary sequence satisfying
\begin{align*}
\norm{\nabla u_j}_{L^{p}(\Omega)}=1,
\qquad \mathcal{D}(u_j)>0,
\qquad \mathcal{D}(u_j)\longrightarrow0.
\end{align*}
To apply \eqref{eq transverse lower bound}, we seek a decomposition
\begin{align*}
u_j=\alpha_j u_1+(u_j-\alpha_j u_1)
\end{align*}
whose remainder satisfies the orthogonality condition
\begin{align*}
\int_\Omega u_1^{p-1}(u_j-\alpha_j u_1)\,dx=0.
\end{align*}
Expanding this condition gives
\begin{align*}
\int_\Omega u_1^{p-1}u_j\,dx
-\alpha_j\int_\Omega u_1^p\,dx=0.
\end{align*}
Since $\int_\Omega u_1^p\,dx=1$, we therefore set
\begin{align*}
\alpha_j:=\int_\Omega u_1^{p-1}u_j\,dx.
\end{align*}
Thus, subtracting $\alpha_j u_1$ removes the component along $u_1$
and leaves a remainder satisfying the required orthogonality condition.
For every $a\in\mathbb R$, H\"older's inequality and the
Poincar\'e inequality imply
\begin{align}\label{eq projection coefficient estimate}
|\alpha_j-a|
&=\left|\int_\Omega u_1^{p-1}(u_j-a u_1)\,dx\right|\notag\\
&\leq\norm{u_j-a u_1}_{L^{p}(\Omega)}\notag\\
&\leq\lambda_1^{-1/p}\norm{\nabla(u_j-a u_1)}_{L^{p}(\Omega)}.
\end{align}
Applying \eqref{eq projection coefficient estimate}, the triangle inequality and
$\norm{\nabla u_1}_{L^p(\Omega)}=\lambda_1^{1/p}$, we obtain
\begin{align*}
\norm{\nabla(u_j-\alpha_j u_1)}_{L^{p}(\Omega)}&=\norm{\nabla(u_j-a u_1)+(a-\alpha_j)\nabla u_1}_{L^p(\Omega)}\\
&\leq\norm{\nabla(u_j-a u_1)}_{L^{p}(\Omega)}
+|a-\alpha_j|\norm{\nabla u_1}_{L^p(\Omega)}\\
&\leq2\norm{\nabla(u_j-a u_1)}_{L^{p}(\Omega)}.
\end{align*}
Taking the infimum over $a$ gives
\begin{align*}
\norm{\nabla(u_j-\alpha_j u_1)}_{L^{p}(\Omega)}&\leq2\mathcal{D}(u_j)\longrightarrow0,\\
\left|1-\lambda_1^{1/p}|\alpha_j|\right|
&\leq\norm{\nabla(u_j-\alpha_j u_1)}_{L^{p}(\Omega)}\longrightarrow0.
\end{align*}
The preceding estimate implies
\begin{align*}
|\alpha_j|\longrightarrow\lambda_1^{-1/p}>0,
\end{align*}
so $\alpha_j\neq0$ for all sufficiently large $j$.
Whenever $\alpha_j<0$, we replace $u_j$ by $-u_j$. Its coefficient then becomes
\begin{align*}
\int_\Omega u_1^{p-1}(-u_j)\,dx=-\alpha_j>0.
\end{align*}
This replacement preserves the gradient normalization, distance, and
quotient, since
\begin{align*}
\norm{\nabla(-u_j)}_{L^p(\Omega)}
&=\norm{\nabla u_j}_{L^p(\Omega)}=1,\\
\mathcal{D}(-u_j)
&=\inf_{a\in\mathbb R}\norm{\nabla(u_j+a u_1)}_{L^p(\Omega)}
=\mathcal{D}(u_j),\\
\mathcal{E}(-u_j)&=\mathcal{E}(u_j),
\qquad \mathcal Q_p(-u_j)=\mathcal Q_p(u_j).
\end{align*}
Relabeling the functions and their coefficients, we may therefore arrange that
\begin{align*}
\alpha_j>0\quad\text{for large }j,
\qquad \alpha_j\longrightarrow\lambda_1^{-1/p}>0.
\end{align*}
To write the rescaled functions as perturbations of $u_1$, define
\begin{align*}
\varphi_j:=\frac{u_j}{\alpha_j}-u_1
=\frac{u_j-\alpha_j u_1}{\alpha_j},
\qquad \frac{u_j}{\alpha_j}=u_1+\varphi_j.
\end{align*}
The remainder estimate and the fact that $\alpha_j$ tends to a positive
number give convergence to zero, while the definition of $\alpha_j$
gives orthogonality:
\begin{align*}
\norm{\nabla\varphi_j}_{L^{p}(\Omega)}
&\leq\frac{2\mathcal{D}(u_j)}{\alpha_j}\longrightarrow0,\\
\int_\Omega u_1^{p-1}\varphi_j\,dx
&=\frac{\alpha_j}{\alpha_j}-1=0.
\end{align*}
The perturbations are nonzero since
\begin{align*}
\varphi_j=0
\quad\Longrightarrow\quad u_j=\alpha_j u_1
\quad\Longrightarrow\quad \mathcal{D}(u_j)=0,
\end{align*}
contrary to the choice of the sequence.
Since $u_j=\alpha_j(u_1+\varphi_j)$ and $\alpha_j>0$, both terms in the
deficit scale by $\alpha_j^p$:
\begin{align*}
\mathcal{E}(u_j)
&=\norm{\nabla u_j}_{L^p(\Omega)}^p
-\lambda_1\norm{u_j}_{L^p(\Omega)}^p\\
&=\alpha_j^p\left(
\norm{\nabla(u_1+\varphi_j)}_{L^p(\Omega)}^p
-\lambda_1\norm{u_1+\varphi_j}_{L^p(\Omega)}^p\right)\\
&=\alpha_j^p\mathcal{E}(u_1+\varphi_j).
\end{align*}
For the distance, the same substitution gives
\begin{align*}
\mathcal{D}(u_j)
&=\inf_{a\in\mathbb R}
\norm{\nabla\bigl(\alpha_j(u_1+\varphi_j)-a u_1\bigr)}_{L^p(\Omega)}\\
&=\alpha_j\inf_{a\in\mathbb R}
\norm{\nabla\left(\varphi_j-
\left(\frac{a}{\alpha_j}-1\right)u_1\right)}_{L^p(\Omega)}\\
&=\alpha_j\mathcal{D}(\varphi_j),
\end{align*}
where the last equality holds since $a/\alpha_j-1$ ranges over all of
$\mathbb R$ as $a$ does. Finally, choosing $a=0$ in the infimum gives
\begin{align*}
\mathcal{D}(\varphi_j)
=\inf_{a\in\mathbb R}\norm{\nabla(\varphi_j-a u_1)}_{L^p(\Omega)}
\leq\norm{\nabla\varphi_j}_{L^p(\Omega)}.
\end{align*}
Since the deficit is nonnegative, \eqref{eq transverse lower bound}
now gives
\begin{align*}
\liminf_{j\to\infty}\mathcal Q_p(u_j)
&=\liminf_{j\to\infty}
\frac{\mathcal{E}(u_1+\varphi_j)}{\mathcal{D}(\varphi_j)^p}\\
&\geq\liminf_{j\to\infty}
\frac{\mathcal{E}(u_1+\varphi_j)}{\norm{\nabla\varphi_j}_{L^{p}(\Omega)}^p}
\geq c_{\mathrm{deg}}(p).
\end{align*}
The sequence $(u_j)$ was arbitrary. Together with the upper bound
\eqref{eq local upper bound}, this proves
\begin{align*}
c_{\mathrm{loc}}(p)=c_{\mathrm{deg}}(p)
=(p-1)(1+r_0)^{2-p}
\end{align*}
and the proof is complete.
\end{proof}

{\bf Acknowledgements.} AI tools were used during the preparation of this manuscript. All mathematical arguments and proofs presented in the paper were developed and checked by the authors.

\bibliographystyle{alpha}
\bibliography{references}

\end{document}